\documentclass[11pt]{article} %
\usepackage{fullpage}
\usepackage{amsthm}
\usepackage{amsmath, amssymb, natbib, graphicx, url}
\usepackage{color}
\usepackage{todonotes}
\usepackage{dsfont}
\usepackage{caption}
\usepackage{subcaption}
\usepackage{comment}
\usepackage{hyperref}
\definecolor{refcol}{rgb}{0.1,0,0.6}
\hypersetup{colorlinks}
\hypersetup{linkcolor=refcol, citecolor=refcol}
\usepackage{wrapfig}
\usepackage{pifont}
\usepackage[T1]{fontenc}
\usepackage{xspace}

\newcommand{\E}{\mathbb{E}}

\newcommand{\Prob}{\mathbb{P}}
\newcommand{\R}{\mathbb{R}}

\newcommand{\1}{1\hspace{-0.098cm}\mathrm{l}}

\newcommand{\XM}{\mathcal X}
\newcommand{\YM}{\mathcal Y}
\newcommand{\LCB}{\operatorname{LCB}}
\newcommand{\UCB}{\operatorname{UCB}}
\newcommand{\GPLCB}{\textup{\textsc{GP-LCB}}\xspace}
\newcommand{\GPUCB}{\textup{\textsc{GP-UCB}}\xspace}

\newcommand{\eps}{\varepsilon}

\usepackage{enumitem}
\usepackage[normalem]{ulem}

\DeclareMathOperator{\argmin}{arg\min}

\usepackage{mathtools}

\usepackage{algorithm,algorithmic} 
\usepackage{authblk}

\newtheorem{theorem}{Theorem}[section]

\newtheorem{corollary}[theorem]{Corollary}

\newtheorem{example}[theorem]{Example}

\newtheorem{lemma}[theorem]{Lemma}

\newtheorem{proposition}[theorem]{Proposition}
\newtheorem{remark}[theorem]{Remark}

\newtheorem{assumption}[theorem]{Assumption}

\definecolor{sw}{rgb}{0,0.5,0.2}

\title{Bias-aware Bayesian Optimization for Bilevel Learning in Inverse Problems} 
\author[1]{Mike Baumann}
\author[1]{Simone Göttlich}
\author[1]{Simon Weissmann}
\date{}

\affil[1]{\normalsize
  Institute of Mathematics, University of Mannheim, 68138 Mannheim, Germany\\

    \texttt{\{mike.baumann, goettlich, simon.weissmann\}@uni-mannheim.de}
}

\date{}

\begin{document}

\maketitle

\begin{abstract}
Hyperparameter selection for variational inverse problems can be formulated as a bilevel optimization problem in which each evaluation of the outer objective requires solving one or several lower-level reconstruction problems. In large-scale inverse problems, solving these problems to high accuracy can be computationally expensive, while derivatives of the upper-level objective may be unavailable. 
We propose a bias-aware Bayesian optimization framework that explicitly accounts for the error introduced by inexact lower-level solves.
The outer objective is modeled by a Gaussian process, while computable error bounds for the approximate inner solutions yield bounds on the resulting observation bias. 
We incorporate these bias bounds into Gaussian process confidence intervals and derive a corresponding bias-aware acquisition rule. We establish high-probability regret bounds and characterize accuracy schedules that preserve sublinear cumulative regret. We further adapt a confidence-gap optimality certificate to biased evaluations and establish sufficient conditions for finite
termination with a prescribed accuracy guarantee. Numerical experiments on signal denoising and computed tomography demonstrate that adapting the accuracy of the inner solves can substantially reduce computational effort compared to fixed high-accuracy evaluations, while retaining accurate hyperparameter selection and informative optimality certificates.

\end{abstract}



\section{Introduction}
Inverse problems \cite{BB2018,EHN1996} arise in a wide range of applications, including medical imaging,
geophysics, signal processing, and engineering. Given a forward model relating an unknown quantity to observable data, the objective is to recover the unknown from
possibly noisy observations. Since inverse problems are often ill-posed, small
perturbations in the observed data may lead to large changes in the reconstruction,
making direct inversion unstable or infeasible. Variational regularization \cite{scherzer2009variational} addresses this difficulty by replacing the inverse problem with a well-posed optimization problem that combines a data-fidelity term with one or
more regularization terms. These terms incorporate prior information about the unknown solution, while associated hyperparameters determine their relative strength. The choice of these hyperparameters can substantially affect reconstruction quality and is therefore an important part of the solution procedure.

The selection of regularization parameters can be formulated as a bilevel optimization problem \cite{KunischPock2013}. At the lower level,
the inverse problem is solved for a given choice of hyperparameters, while the
upper-level objective measures the quality of the resulting reconstruction. Optimizing
this objective can be computationally demanding, since every upper-level evaluation
requires solving one or several lower-level inverse problems. Moreover, derivatives
of the upper-level objective may be unavailable or prohibitively expensive to compute.

Bayesian optimization provides a derivative-free framework for optimizing such
expensive black-box objectives. By constructing a probabilistic surrogate of the
upper-level objective and sequentially selecting informative evaluation points,
Bayesian optimization can reduce the number of costly objective evaluations required
to identify suitable hyperparameters. Standard theoretical analyses of Gaussian
process-based Bayesian optimization, however, typically assume that observations of
the objective are unbiased.

In the bilevel setting considered here,  this assumption makes it difficult to exploit a natural trade-off between evaluation accuracy and computational cost.  
Solving every lower-level problem to high accuracy yields
accurate evaluations of the upper-level objective, but may be unnecessarily expensive,
particularly during the early stages of the outer optimization. Terminating the
lower-level solver early reduces computational cost, but introduces a systematic bias
into the observed upper-level objective. Although this bias is generally unknown, its magnitude can be controlled through the accuracy of the lower-level solve.

Motivated by this observation, we study Bayesian optimization with noisy observations subject to an unknown but controllably bounded bias. We develop a bias-aware Gaussian process optimization method that incorporates computable bounds on this bias into its acquisition rule. This allows the accuracy of individual lower-level solves to be balanced against their computational cost while retaining theoretical control of the outer optimization procedure.
\subsection{Related work}
Our work lies at the intersection of Bayesian optimization under imperfect observations and bilevel learning with inexact lower-level solves.

\paragraph{Gaussian processes under imperfect observations}
Gaussian process upper confidence bound (GP-UCB) methods were introduced by Srinivas et al. \cite{Srinivas_2012}, who established high-probability regret bounds for GP bandits with noisy, unbiased observations.
Their analysis forms the basis for our confidence-bound and regret arguments. Robust GP methods have since been developed to account for corrupted observations. In particular, Bogunovic et
al.~\cite{bogunovic2020corruption} incorporate the effect of
adversarial corruptions into enlarged confidence bounds and
derive regret guarantees depending on a corruption budget.
Their confidence-bound construction is closely related to ours.
Bogunovic and Krause~\cite{bogunovic2021misspecified} study
objectives that differ uniformly from an approximating RKHS
function, treating both known and unknown misspecification bounds.

Whereas these works constrain errors through a total corruption
budget or a uniform model-misspecification bound, we use
evaluation-specific bounds on numerical errors arising from
inexact lower-level solves. These bounds can be controlled
through solver accuracy, introducing a trade-off between
evaluation accuracy and computational cost. We exploit this
structure to relate regret and stopping guarantees to the
prescribed evaluation accuracies.

\paragraph{Bilevel learning and inexact lower-level solves}
Bilevel optimization is an established framework for data-driven parameter learning in variational inverse problems. Early work by Kunisch and Pock~\cite{KunischPock2013} introduced a bilevel learning approach for parameter selection in variational imaging models. Various extensions to more general regularization models and inverse problems have subsequently been considered; see, e.g., \cite{CCDSV16,DSV17,HKB18}.

A practical challenge is that bilevel algorithms often access only approximate lower-level solutions. Ehrhardt and Roberts~\cite{ehrhardt2021inexact} develop an inexact derivative-free trust-region framework in which lower-level problems are solved to a prescribed accuracy. The same authors later analyzed the effect of inexact hypergradients in first-order bilevel learning~\cite{ER24}. Salehi et al.~\cite{SMR25} develop an adaptively inexact first-order method in which the lower-level accuracy is adjusted throughout optimization. Staudigl et al.~\cite{staudigl2025derivative} instead consider stochastic derivative-free bilevel optimization for inverse problems with controlled lower-level approximation errors. Building on this zero-order approach, Chada et al.~\cite{chada2026multilevelmontecarlozerothorder} develop a multilevel Monte Carlo method that couples Gaussian smoothing of the upper-level objective with a hierarchy of lower-level solution accuracies. Beyond the inverse-problem setting, Diouane et al.~\cite{diouane_inexact_2024} analyze inexact direct-search methods for bilevel optimization under a fixed-accuracy lower-level oracle. 

These works address the computational trade-off arising from inexact lower-level solves using a range of first-order and derivative-free outer-level optimization methods. Our approach differs in the treatment of the outer problem: rather than applying a classical optimization method to the upper-level objective, we model it by a Gaussian process and interpret the error caused by an inexact lower-level solution as a bounded bias in its observation. This allows lower-level accuracy guarantees to be incorporated directly into the confidence bounds and acquisition rule of the Bayesian optimization procedure.

\paragraph{Bayesian optimization for bilevel problems}
An early Bayesian optimization approach to bilevel problems was proposed by Kieffer et al.~\cite{Kieffer2017}. Fu et al.~\cite{fu2024convergence} study Bayesian bilevel optimization with inexact lower-level solutions, modeling the excess risk induced by a finite number of SGD iterations as noise in the outer-level Bayesian optimization problem. Ekmekcioglu et al.~\cite{ekmekcioglu2024bayesian} consider bilevel problems in which both the upper- and lower-level objectives are expensive black-box functions. They construct Gaussian process surrogate models for both levels and design an acquisition strategy that exploits information across lower-level subproblems. In contrast, we assume that the lower-level problem has a known optimization structure and can be solved numerically with a controllable accuracy. Rather than constructing a surrogate for the lower-level objective, we exploit computable error bounds for its approximate solution to quantify the resulting bias in the upper-level observation. More recent work has developed increasingly integrated Bayesian treatments of the two levels. In particular, Chew et al.~\cite{pmlr-v267-chew25a} introduce BILBO, which jointly accounts for uncertainty in the upper- and lower-level problems using confidence-bound-based trusted sets, while Kanayama et al.~\cite{pmlr-v337-kanayama26a} propose an information-theoretic acquisition strategy for expensive black-box functions at both levels.

Our work connects the use of controllably inexact lower-level solves in bilevel optimization with confidence-based Gaussian process optimization under biased observations. Stopping criteria for Bayesian optimization have been studied
from both practical and theoretical perspectives.
Makarova et al.~\cite{makarova2022automatic} use a confidence-gap
bound on simple regret to terminate hyperparameter optimization.
Wang et al.~\cite{wang2026regret} develop regret-based stopping
criteria with $(\epsilon,\delta)$-optimality guarantees. Our analysis incorporates controlled evaluation bias into the confidence bounds and
establishes sufficient conditions on the approximation errors
for finite termination.

\subsection{Contributions}
Our main contributions are as follows. 
\begin{itemize}
\item We formulate a Bayesian optimization framework for noisy objective
    evaluations subject to an unknown but pointwise bounded bias, motivated by
    inexact lower-level solves in bilevel learning for inverse problems.
    \item We formulate bias-aware Gaussian process confidence bounds and use them to
    construct an acquisition rule that accounts for bias from inexact objective evaluations.
    \item We establish high-probability regret guarantees and characterize
accuracy schedules that retain sublinear regret. In addition, we
adapt confidence-gap certification to the biased setting and
relate finite termination to the decay of approximation errors.

    \item We demonstrate numerically that controlling the accuracy of the lower-level
    solves can substantially reduce computational effort while retaining accurate
    hyperparameter selection and informative optimality certificates.
\end{itemize}

\section{Problem formulation and background}
We consider linear inverse problems with a bounded forward operator $A : \XM \to \YM$,
where $\XM$ and $\YM$ are possibly infinite-dimensional Hilbert spaces. Given noisy
observations $y^\dagger \in \YM$ satisfying
\begin{equation}\label{eq:ip}
    y^\dagger = Ax^\dagger + \xi,
\end{equation}
the inverse problem consists of reconstructing the unknown
$x^\dagger \in \XM$ from $y^\dagger$. We assume that the observation noise is
Gaussian, $\xi \sim \mathcal{N}(0,C)$, with covariance operator $C$.
\subsection{Hyperparameter selection in variational inverse problems}
Variational methods address inverse problems by recasting the reconstruction task as an optimization problem. Given observed data $y^\dagger \in \YM$, one seeks a reconstruction
\begin{equation}\label{eq:variational-objective}
    x_\lambda(y^\dagger) \in 
    \argmin_{x \in \XM}
    \left\{
        \mathcal{D}(Ax,y^\dagger) + S_\lambda(x)
    \right\}.
\end{equation}
The first term $\mathcal{D}: \YM\times \YM \rightarrow \R$ measures the discrepancy between predicted data and the observation. The second term denotes the regularization functional $S_\lambda:\XM \rightarrow \R$, which can be used to avoid overfitting, penalize undesirable features of the reconstruction \cite{Arridge_Maass_Oktem_Schonlieb_2019} and embed prior knowledge on the underlying structure of the signal $x^\dagger$. The functional $S_\lambda$ is parametrized by a hyperparameter 
$\lambda \in \Lambda \subset \mathbb{R}^d$, which controls the strength or structure of the imposed regularization.

For a fixed regularization model, different hyperparameters $\lambda$ can lead to completely different reconstructions and a careful selection is thus equally important.

The hyperparameter selection problem can be formulated as a bilevel optimization problem, allowing the structured learning of optimal hyperparameters \cite{Arridge_Maass_Oktem_Schonlieb_2019}. Here, the signal $X \in \XM$ and the observation $Y \in \YM$, which are related through the observation model (\ref{eq:ip}), are interpreted as random variables in some probability space $(\Omega, \mathcal{F}, \mathbb{P})$ with joint distribution $\mathbb{P}_{(X,Y)}$.

The resulting bilevel formulation of the hyperparameter optimization problem is
\begin{equation}\label{eq:bilevel}
\begin{cases}
        \lambda^\star \in \argmin_{\lambda\in \Lambda} \E_{(X,Y)}\Big[ \ell(X,x_{\lambda}(Y))\Big] \quad &(\text{outer problem})\\
        x_\lambda(y^\dagger)\in\argmin_{x\in\mathcal{X}}\Big(\mathcal{D}(Ax, y^\dagger)
+S_\lambda(x)
\Big) \quad &(\text{inner problem}),
    \end{cases}
\end{equation}
 where the reconstruction error is measured according to some measurable and integrable loss function $\ell: \XM\times \XM \rightarrow \R$. \\
The outer problem therefore consists of a stochastic optimization problem, encoding the goal of finding a hyperparameter that minimizes the expected reconstruction error made by solving the corresponding variational objective (\ref{eq:variational-objective}). Each evaluation of the upper-level objective requires solving the corresponding variational objective (\ref{eq:variational-objective}) in the lower-level. 

\begin{assumption}\label{ass:inverse-problem-setting}In the following, we want to make some assumptions:
    \begin{enumerate}[label=(\roman*)]
     \item \emph{Well-definedness.} The inner problem $\argmin_{x\in\mathcal{X}}(\mathcal{D}(Ax, y^\dagger)
+S_\lambda(x))$ admits a unique solution $x_\lambda(y^\dagger)$
            for all $y^\dagger \in \mathcal{Y}$ and $\lambda \in \Lambda$.
        \item \emph{Measurability.} The solution mapping $y^\dagger \mapsto x_\lambda(y^\dagger)$ is measurable for all $\lambda \in \Lambda$.
      \item \emph{Finite parameter space.} The hyperparameter space $\Lambda $ is finite.
     \end{enumerate}
\end{assumption}

Assumptions \ref{ass:inverse-problem-setting} (i)+(ii) ensure that the  reconstruction map $x_\lambda:\YM\to\XM$ is well defined, and the upper-level objective can be written as 

\[
    f:\Lambda \to \R, \qquad \lambda \mapsto \E_{(X,Y)}\Big[\ell\bigl(X,x_{\lambda}(Y)\bigr)\Big].
\]

The goal is to minimize $f$ over $\Lambda$. Assumption~\ref{ass:inverse-problem-setting}(iii) matches the finite-domain setting considered later in the Gaussian process bandit analysis. Despite this finite-dimensional formulation, optimizing $f$ remains challenging. Evaluating $f(\lambda)$ requires solving the inner variational problem, and may be computationally expensive to evaluate. This motivates black-box optimization strategies, such as Gaussian process bandit methods, for selecting promising hyperparameters from a limited number of costly objective evaluations.

\subsection{Bayesian optimization approach to learning regularization parameters}
Bayesian optimization is a derivative-free approach for optimizing expensive black-box functions. It constructs a probabilistic surrogate model of the unknown objective and uses an acquisition function to sequentially select informative evaluation points. This makes Bayesian optimization particularly suitable for the bilevel learning problem \eqref{eq:bilevel}, where each evaluation of the upper-level objective requires solving one or several lower-level reconstruction problems.

To introduce the Bayesian optimization framework, let $f:\Lambda\to\R$ be an unknown objective function on a finite domain $\Lambda\subset\R^d$. Let $(\Omega, \mathcal{F}, \Prob)$ be a probability space on which all random quantities below are defined.
At each round $t\geq 1$, an algorithm selects a point $\lambda_t\in \Lambda$ and observes a noisy function value
\[
    z_t = f(\lambda_t) + \eps_t,
\]
where $\eps_t$ denotes the observation noise.
\begin{assumption}
    Let $\mathcal{F}_{t}=\sigma(z_1,\lambda_1, \dots, z_t, \lambda_t)$ and $\mathcal{F}_0\coloneqq \{\varnothing, \Omega\}$.
    \begin{enumerate}[label=(\roman*)]
        \item The selected point $\lambda_t$ is $\mathcal F_{t-1}$-measurable.
        \item Given $\mathcal F_{t-1}$, the noise $\eps_t$ is independent of $f$ and satisfies $\eps_t\mid\mathcal{F}_{t-1}\sim \mathcal{N}(0,\sigma_\eps^2(\lambda_t))$.
        \item The pointwise variances  $\sigma_\eps^2(\lambda)>0$ are known for all $\lambda\in\Lambda$.
    \end{enumerate}
\end{assumption}
The noise covariance matrix $\Sigma_t$ collects the variances along the observation trajectory $(\lambda_s)_{s=1}^t$ as $
\Sigma_t = diag\left(\sigma_\eps^2(\lambda_1),\dots, \sigma_\eps^2(\lambda_t)\right) \in \R^{t \times t}.$
Bayesian optimization uses a probabilistic surrogate model for $f$
and selects evaluation points sequentially by means of an acquisition
function derived from this model.
After each observation, the surrogate model is updated.
It thereby represents the epistemic uncertainty resulting from the unknown objective function.
In this work we model the function by a centered Gaussian process prior $f \sim \mathcal{GP}(0,k)$,
where $k:\Lambda\times \Lambda\to\R$ is a positive definite and bounded kernel with $\kappa^2\coloneqq\sup_{\lambda\in\Lambda}k(\lambda,\lambda)$. 
Given observations $(\lambda_s,z_s)_{s=1}^t$, under the Gaussian noise assumption the posterior distribution remains a Gaussian Process with posterior mean and covariance updated by

\begin{align*}
    \mu_t(\lambda)
    &=
    k_{1:t}(\lambda)^\top
    (K_t+\Sigma_t)^{-1}
    z_{1:t},\qquad k_t(\lambda, \lambda')=
    k(\lambda,\lambda')
    -
    k_{1:t}(\lambda)^\top
    (K_t+\Sigma_t)^{-1}
    k_{1:t}(\lambda'),
\end{align*}
for $\lambda, \lambda' \in \Lambda$, where
$
    k_{1:t}(\lambda)
    \coloneqq
    \begin{pmatrix}
        k(\lambda_1, \lambda) & \cdots & k(\lambda_t,\lambda)
    \end{pmatrix}^\top$, $z_{1:t}
    \coloneqq
    \begin{pmatrix}
        z_1 & \cdots & z_t
    \end{pmatrix}^\top
$
and $K_t\in\R^{t\times t}$ is the kernel matrix with entries $[K_t]_{ij}=k(\lambda_i,\lambda_j)$.
We write $\sigma_t^2(\lambda) \coloneqq k_t(\lambda, \lambda)$ for the posterior variance.
In the hyperparameter selection problem, the expected objective 
\[
    f(\lambda)
    =
    \E_{(X,Y)}
    \Big[
        \ell\bigl(X,x_\lambda(Y)\bigr)
    \Big]
\]
is typically not available in closed form. Given a training set of i.i.d. samples
$(X_i,Y_i)_{i=1}^N \sim \mathbb{P}_{(X,Y)}$, it can be approximated by the empirical objective
\begin{equation}\label{eq:empirical-objective}
    \widehat f_N(\lambda)
    \coloneqq
    \frac{1}{N}
    \sum_{i=1}^N
    \ell\bigl(X_i,x_\lambda(Y_i)\bigr).
\end{equation}
For example, if $\XM=\R^n$ and $\ell(x,x')=\|x-x'\|_1$, then
\begin{equation}\label{eq:monte-carlo-obs}
    \frac{1}{N}
    \sum_{i=1}^N
    \|X_i-x_\lambda(Y_i)\|_1
    =
    f(\lambda)+\eps_N(\lambda)\,.
\end{equation}
Here, $\varepsilon_N(\lambda):=\hat f_N(\lambda)-f(\lambda)$ denotes the finite-sample error, which is treated as observation noise in our Bayesian optimization framework. We emphasize that the Gaussian process prior and the Gaussian noise assumptions are modeling choices rather than direct consequences of the bilevel formulation. They provide a tractable probabilistic setting for analyzing the effect of inexact objective evaluations on Bayesian optimization. In particular, our aim is to understand how numerical approximation errors should be incorporated into confidence bounds and how the accuracy of individual evaluations enters. 

\subsection{Inexact objective evaluations}

Solving the variational problem \eqref{eq:variational-objective} to high accuracy can be expensive, especially in large-scale inverse problems where each solve may involve repeated applications of the forward operator and its adjoint. It is therefore natural to use approximate inner solutions
$\widehat x_\lambda(Y_i)$ instead. This reduces computational cost, but introduces a systematic error in the empirical upper-level objective. The following shows how an accuracy bound for the inner solutions translates into a bounded bias in the objective evaluation.

\begin{lemma}\label{lem:inner-error-to-objective-bias}
    Let the loss function $\ell:\mathcal X\times\mathcal X\to\R$ be 
$L$-Lipschitz continuous in its second argument, i.e. $|\ell(x,u)-\ell(x,v)|\leq L \|u-v\|_\ell$
for all $x,u,v\in\mathcal X$ and some norm $\|\cdot\|_\ell$. 

Suppose that $\|\widehat x_\lambda(Y)-x_\lambda(Y)\|_\ell
\leq b$
for all $\lambda\in\Lambda$, almost every $Y$ and some $b>0$.
    Then
    \[
        \frac{1}{N}
        \sum_{i=1}^N
        \ell(X_i,\widehat x_\lambda(Y_i))
        =
        f(\lambda)
        +
        \eps_N(\lambda)
        +
        r_N(\lambda),
    \]
    where $r_N(\lambda)
        \coloneqq
        \frac{1}{N}
        \sum_{i=1}^N
        \left(
            \ell(X_i,\widehat x_\lambda(Y_i))
            -
            \ell(X_i,x_\lambda(Y_i))
        \right)$
    satisfies $|r_N(\lambda)|\leq Lb$.
\end{lemma}

\begin{proof}
    By adding and subtracting the empirical objective with exact inner solutions, we obtain
    \begin{align*}
        \frac{1}{N}
        \sum_{i=1}^N
        \ell(X_i,\widehat x_\lambda(Y_i))
        =
        \frac{1}{N}
        \sum_{i=1}^N
        \ell(X_i,x_\lambda(Y_i))
        +
        r_N(\lambda) =
        f(\lambda)
        +
        \eps_N(\lambda)
        +
        r_N(\lambda).
    \end{align*} 
    It remains to bound this term. Using the triangle inequality and the Lipschitz assumption,
    \begin{align*}
        |r_N(\lambda)|
        \leq
        \frac{1}{N}
        \sum_{i=1}^N
        \left|
            \ell(X_i,\widehat x_\lambda(Y_i))
            -
            \ell(X_i,x_\lambda(Y_i))
        \right| \leq
        \frac{L}{N}
        \sum_{i=1}^N
        \|\widehat x_\lambda(Y_i)-x_\lambda(Y_i)\|_\ell \leq L b.
    \end{align*}
\end{proof}

    Note that in particular for $\XM = \R^d$ the loss $\ell(x,x')=\|x-x'\|_1$ satisfies the Lipschitz assumption in the previous Lemma. 
    For quadratic losses, 
    it only holds under suitable moment conditions on the reconstruction error.

These results motivate to consider the extended observation model \begin{equation}\label{eq:biased-observation-model}
z_t = f(\lambda_t)+ \eps_t(\lambda_t) + b_t(\lambda_t),
\end{equation}
where $b_t(\lambda_t)$ denotes an additive, pointwise bias. 

\begin{assumption}\label{ass:prob}
    \begin{enumerate}[label=(\roman*)]
        \item A bias bound $\widehat b_t(\lambda_t)
        \geq |b_t(\lambda_t)|$ a.s. is known.
        \item Let $\mathcal F_t=\sigma(z_s,\lambda_s,\hat b_s:
        1\leq s\leq t)$, $\mathcal F_0=\{\varnothing,\Omega\}$. The point $\lambda_t$ is
        $\mathcal F_{t-1}$-measurable.
        \item Let $\mathcal H_t=\sigma(z_s,\lambda_s,b_s,\hat b_s:
        1\leq s\leq t)$, $\mathcal H_0=\{\varnothing,\Omega\}$. Given $\mathcal H_{t-1}$,
        $\eps_t$, $f$ and $(b_t,\hat b_t)$ are mutually
        independent, with
        $\eps_t\sim\mathcal N(0,\sigma_\eps^2(\lambda_t))$
        conditionally on $\mathcal H_{t-1}$.
        \item The variances $\sigma_\eps^2(\lambda)>0$
        are known for all $\lambda\in\Lambda$.
    \end{enumerate}
\end{assumption}

The probabilistic assumptions in Assumption~\ref{ass:prob} are adopted to obtain Gaussian process confidence bounds for the biased observation model. In particular, the conditional independence requirement ensures that the standard Gaussian confidence argument remains applicable after accounting for the unknown observation biases. In practical bilevel learning, however, the sampling error and the bias induced by inexact lower-level solves may depend on the same data, and observation noise variances are typically estimated. These properties are not generally covered by the assumed GP observation model. 
The high-probability regret and stopping guarantees established below apply under the stated probabilistic assumptions, while the corresponding certificates in the numerical experiments are interpreted as model-based quantities.

Importantly, the bias correction itself does not rely on these independence assumptions. Given valid pointwise bias bounds, the perturbation of the kernel predictor can be bounded deterministically. This suggests an alternative setting in which the objective belongs to the reproducing kernel Hilbert space (RKHS) associated with the kernel and the sampling noise is conditionally sub-Gaussian with respect to the pre-evaluation filtration. Then, kernel-regression concentration bounds can be combined with the same deterministic bias correction without requiring a conditionally Gaussian posterior or independence between the bias and the objective. Suitable assumptions on the sampling noise remain necessary, and the confidence parameters and proofs would require adaptation. We do not pursue this extension, as we focus on deriving and interpreting the bias-aware optimization principle within the Gaussian process framework.

While the probabilistic assumptions above provide an idealized framework for analyzing the outer optimization, the bounds on the numerical bias can be justified directly through properties of the lower-level problem. Following Ehrhardt and Roberts \cite{ehrhardt2021inexact}, we briefly discuss sufficient conditions for well-posedness of the lower-level problem and for obtaining computable error bounds for approximate inner solutions. For this discussion, we restrict to $\XM=\R^n$ and $\YM=\R^m$.

If for every  $y\in\YM$ and $\lambda\in\Lambda$, the inner objective
    \[g_{\lambda,y}(x)
        \coloneqq
        \mathcal{D}(Ax,y)+S_\lambda(x)\] is $\mu_{\lambda,y}$-strongly convex for some $\mu_{\lambda,y}>0$, then $g_{\lambda,y}$ admits a unique minimizer $x_\lambda(y)$ for every $y\in\YM$ and $\lambda\in\Lambda$. 
Under strong convexity and differentiability of the inner objective $g_{\lambda,y}$, we use a similar a posteriori stopping criterion as discussed in Erhardt and Roberts \cite[Section 2.3.3]{ehrhardt2021inexact} to control the accuracy of the lower level solutions. To ensure that for some fixed $y\in \YM$ and $\lambda\in \Lambda$, the L1-error is bounded by some $b>0$, we require that $\widehat x_\lambda(y)$ satisfies $\|\nabla g_{\lambda,y}(\widehat x_\lambda(y))\|_2\leq\frac{\mu_{\lambda, y} b}{\sqrt n}$, which implies \[
        \|\widehat x_\lambda(y)-x_\lambda(y)\|_1
        \leq
        \sqrt n\,
        \|\widehat x_\lambda(y)-x_\lambda(y)\|_2
        \leq
        \frac{\sqrt n}{\mu_{\lambda, y}}
        \|\nabla g_{\lambda,y}(\widehat x_\lambda(y))\|_2.
    \]

Alternatively, if we further assume $L_{\lambda, y}$-smoothness of $g_{\lambda,y}(\widehat x_\lambda(y))$ for all $\lambda\in \Lambda$ and $y \in \YM$, given an accuracy estimate of the initial point, a minimal number of steps can be derived for different minimization algorithms, giving the same guarantee on the approximation accuracy. For instance, for Gradient Descent with step size $\tau \coloneqq \frac{2}{L_{\lambda,y} + \mu_{\lambda,y}}$, i.e.
\[
x_\lambda^{(k)}(y)
=
x_\lambda^{(k-1)}(y)
-
\tau
\nabla g_{\lambda,y}
\left(x_\lambda^{(k-1)}(y)\right),
\qquad
k = 1,\ldots,K.
\]
            
Nesterov \cite{nesterov2013introductory}, Theorem 2.1.15 shows the linear convergence rate 
\[
\|x_\lambda^{(k)}(y) - x_\lambda(y)\|^2 \leq \left( \frac{L-\mu}{L+\mu}\right)^{2k} \|x_\lambda^{(0)}(y) - x_\lambda(y)\|^2, \qquad
k = 1,\ldots,K.
\]
Similarly, linear convergence rates were shown for the FISTA algorithm \cite{beck2009fast} under some assumptions, such as e.g. strong convexity (see e.g. Chambolle and Pock \cite{chambolle2016introduction}).

\begin{example}[\cite{ehrhardt2021inexact}, Section 2.1]
    Consider the inner objective given by \[
g_{\lambda,\tau, \nu, y} = \frac{1}{2} \|Ax-y\|^2 + \frac{\lambda}{2}\|x\|^2 + \tau TV_\nu(x),
\]
where $TV_\nu: \R^{n_x} \rightarrow \R$ with $x \mapsto \sum_{i=1}^{n_x -1}\sqrt{|x_{i+1}-x_i|^2+|\nu|^2}$ denotes a smoothed version of the total variation regularization function. This inner objective is $\mu$-strongly convex and $L$-smooth with $L \leq \|A^\top A\|+ \tau \frac{\|D\|^2}{\nu} + \lambda$ and $\mu \geq \lambda_{min}(A^\top A)+\lambda$ with discrete difference operator $D$.
\end{example}

\section{Bias-aware Bayesian Optimization}
\subsection{Gaussian Process Upper Confidence Bound}

A classical confidence-based Bayesian optimization method for noisy, but unbiased observations is the Gaussian
Process Upper Confidence Bound (\GPUCB) algorithm of
Srinivas et al.~\cite{Srinivas_2012}. Since we consider minimization, we use
its equivalent lower-confidence-bound formulation,
\begin{equation}\label{eq:gp-lcb}
    \lambda_{t+1}
    \in
    \argmin_{\lambda\in\Lambda}
    \{
        \mu_{t}(\lambda)
        -
        \sqrt{\beta_{t+1}}\,\sigma_{t}(\lambda)
    \},\quad t\ge0\,,
\end{equation}
where $(\beta_t)_{t\geq1}$ controls the width of the confidence bounds.
Let $\lambda^*\in\argmin_{\lambda\in\Lambda}f(\lambda)$ denote an optimal
parameter. The instantaneous regret at iteration $t$ is defined as
    $r_t
    \coloneqq
    f(\lambda_t)-f(\lambda^*)$,
and the cumulative regret after $T$ iterations is $R_T
    \coloneqq
    \sum_{t=1}^T r_t
    =
    \sum_{t=1}^T
    \bigl(f(\lambda_t)-f(\lambda^*)\bigr).$

The GP-LCB regret analysis is commonly expressed in terms of the maximum
information gain associated with the Gaussian observation model. 

For any sequence
$A=(a_1,\ldots,a_t)\in\Lambda^t$, let $f_A := (f(a_1),\ldots,f(a_t))^\top\in\R^t$,
and define the auxiliary, unbiased observations
\[
    \widetilde z_A := f_A + \varepsilon_A, \qquad \varepsilon_A \sim \mathcal{N}(0,\Sigma_A),
\]
where $\Sigma_A := \operatorname{diag}\!( \sigma_\varepsilon^2(a_1),\ldots,\sigma_\varepsilon^2(a_t))$ and $\varepsilon_A$ is independent of $f_A$. The maximum information gain after $t$ observations in this auxiliary model is defined as
\begin{equation}
    \label{eq:max-information-gain}
    \gamma_t
    :=
    \max_{A\in\Lambda^t}
    I(\widetilde z_A;f_A).
\end{equation}
The standard definition of the maximum information gain used in the GP-UCB algorithm reduces to the homoscedastic regime $\sigma_\varepsilon^2(\lambda)\equiv\sigma_\varepsilon^2$ considered in  \cite{Srinivas_2012}. 

\begin{theorem}[\text{Regret bound in the unbiased regime (\cite[Thm. 1]{Srinivas_2012})}] Let \(\delta\in(0,1)\) and $\beta_t = 2\log\left(\frac{|\Lambda|t^{2}\,\pi^{2}}{6\delta}\right)$ and suppose that $\hat b_t=0$ for all $t\ge0$ and $\kappa \leq 1$.
Running \GPLCB with \(\{\beta_t\}_{t\ge 1}\) for a sample \(f\) of a GP with mean function \(0\) and covariance \(k(\lambda,\lambda')\), we obtain a regret bound of
\(\mathcal{O}^*\!\big(\sqrt{T\,\gamma_T\,\log|\Lambda|}\big)\) with high probability.
Precisely,
\[
\mathbb{P}\!\left\{\, R_T \;\le\; \sqrt{\,C_1\,T\,\beta_T\,\gamma_T\,}\ \ \forall\,T\ge 1 \right\}
\;\ge\; 1-\delta,\qquad \text{with}\quad  C_1 \;=\; \dfrac{8}{\log(1+\sigma_\eps^{-2})}.
\]
\end{theorem}

This guarantee relies on unbiased objective evaluations. In our observation model, however, inexact lower-level solves introduce an unknown bias. As illustrated below, ignoring this bias can cause the standard confidence-bound strategy to repeatedly select a suboptimal point.
\begin{figure}
    \centering
\includegraphics[width=\linewidth]{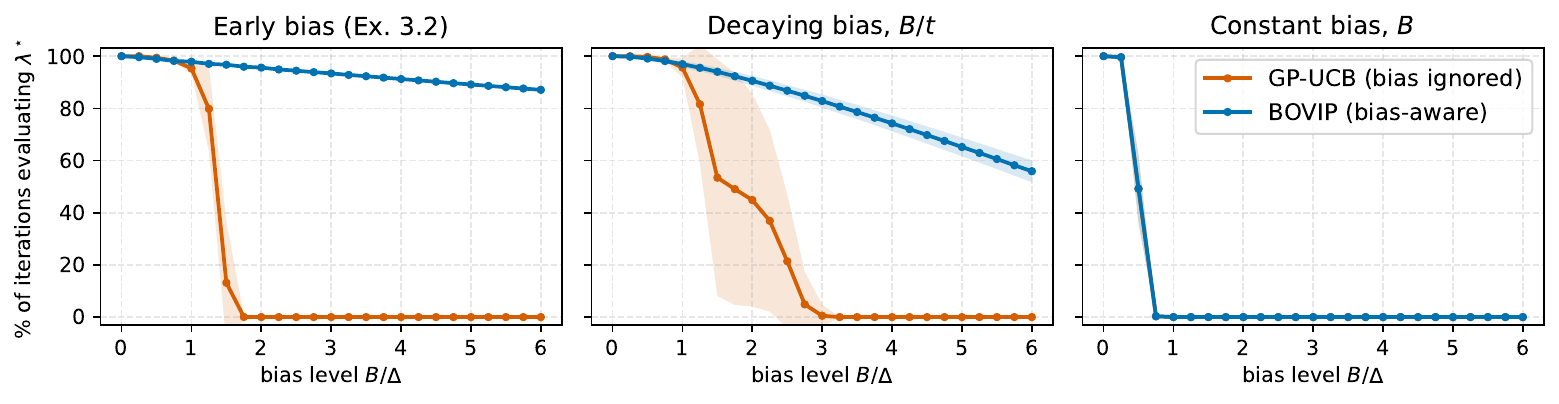}
    \caption{Percentage of iterations in which $\lambda^\star$ is selected, for a bias of size $B$ in the first two iterations (left, Example~3.2), $B/t$ (middle) and
constant $B$ (right); $\Delta = 1$, $\sigma = 0.1$, $T = 100$, mean $\pm$ standard deviation over
500 runs. }
    \label{fig:two-point-example}
\end{figure}
\begin{example}[Failure of uncorrected GP-UCB under biased observations]\label{ex:gp-lcb}

Consider $\Lambda=\{\lambda^\star,\lambda^-\}$ and the objective $f(\lambda) = -\Delta \, \1_{\lambda=\lambda^*}$
with $\Delta>0$. 

Thus $\lambda^\star$ is the unique minimizer. Assume that during the first two iterations both points are selected once and consider the deterministic bias schedule
\[
b_t(\lambda^-) =
\begin{cases}
    -B, & t\in \{1,2\},\\
    0, & t>2,
\end{cases}
\qquad
b_t(\lambda^\star) =
\begin{cases}
    B, & t\in \{1,2\},\\
    0, & t>2,
\end{cases}
\]
with $B>0$. The observations are
\[
    z_t = f(\lambda_t)+\eps_t+b_t(\lambda_t),
    \qquad
    \eps_t\sim\mathcal{N}(0,\sigma_\eps^2).
\]
We use the independent Gaussian process prior with zero mean and kernel $k(\lambda,\lambda') = \mathds{1}_{\lambda=\lambda'}$.

\end{example}

\begin{proposition}\label{prop:biased-gp-ucb-failure}
Let $T>2$ and define $\zeta_T
    \coloneqq
    \sigma_\eps
    \sqrt{2\log(\frac{2T}{\delta})}
    $.
If
\[
    B
    >
    \Delta
    +
    (\sigma_\eps^2+2)\zeta_T
    +
    \sigma_\eps
    \sqrt{\sigma_\eps^2+1}
    \sqrt{\beta_T},
\]
then, with probability at least $1-\delta$, the uncorrected \GPUCB algorithm selects the suboptimal point $\lambda^-$ for all $t=3,\ldots,T$. Consequently $R_T\ge (T-2)\Delta$ with probability at least $1-\delta$.
\end{proposition}
A proof to Proposition \ref{prop:biased-gp-ucb-failure} is provided in the appendix. We show the behaviour of the uncorrected GP-UCB vs. our corrected version (BOVIP) in the two-point example in Figure \ref{fig:two-point-example}. GP-UCB ignores the bias and stops evaluating the optimum once $B$ exceeds the gap by a small
factor, whereas BOVIP keeps evaluating it whenever the bias bound decays.
\subsection{Bias-aware GP-LCB}
\begin{algorithm}[t]
\caption{Bias-aware BO for HPO in Variational Inverse Problems (BOVIP) }
\label{alg:bias-aware-gp-lcb}
\begin{algorithmic}[1]

\REQUIRE Hyperparameter set $\Lambda$, horizon $T$, batch size $N$, accuracy schedule $(\hat{b}_t)_{t=1}^T$.

\STATE Initialize the GP posterior by
$\mu_0(\lambda)=0$ and
$\sigma_0^2(\lambda)=k(\lambda,\lambda)$, and set $\rho_0(\lambda)\equiv 0$.

\FOR{$t=0,\ldots,T-1$}
    \STATE Select 
    \[
        \lambda_{t+1} \in \argmin_{\lambda\in \Lambda} \{\mu_{t}(\lambda)-\sqrt{\beta_{t+1}}\sigma_{t}(\lambda) - \rho_{t}(\lambda) \}.
    \]

    \FOR{$i=1,\ldots,N$}
        \STATE Sample $(X_{t+1}^{(i)},Y_{t+1}^{(i)})\sim\mathbb{P}_{(X,Y)}$.
        \STATE Compute an approximate inner solution
        $\widehat x_{\lambda_{t+1}}(Y_{t+1}^{(i)})$ satisfying
        \[
            \|
                \widehat x_{\lambda_{t+1}}(Y_{t+1}^{(i)})
                -
                x_{\lambda_{t+1}}(Y_{t+1}^{(i)})
            \|
            \leq
            \frac{\hat{b}_{t+1}}{L}.
        \]
    \ENDFOR

    \STATE Observe
    \[
        z_{t+1}
        =
        \frac{1}{N}
        \sum_{i=1}^N
        \ell(
            X_{t+1}^{(i)},
            \widehat x_{\lambda_{t+1}}(Y_{t+1}^{(i)})
        ).
    \]

    \STATE Compute the noise variance estimate.

    \STATE Update the GP posterior $(\mu_{t+1},\sigma_{t+1})$ using $(\lambda_{t+1},z_{t+1})$.
    \STATE Set
    \[
      \rho_{t+1}(\lambda) \coloneqq \sum_{i=1}^{t+1} \widehat b_{i} \,|[k_{1:{t+1}}(\lambda)^\top \,  (K_{t+1} + \Sigma_{t+1})^{-1}]_i|\,.
    \]

\ENDFOR

\STATE Return $\widehat \lambda_T \in \argmin_{\lambda \in \Lambda} \UCB_T(\lambda)$. 
\end{algorithmic}
\end{algorithm}

If the biases were known, the posterior mean given observations
$(\lambda_s,z_s)_{s=1}^t$ would be
\begin{equation}\label{eq:bias-corrected-posterior-mean}
    \mu_t^{\mathrm{corr}}(\lambda)
    \coloneqq
    k_{1:t}(\lambda)^\top
    (K_t+\Sigma_t)^{-1}
    (z_{1:t}-b_{1:t}),
\end{equation}
where
$b_{1:t}\coloneqq
(b_1(\lambda_1),\ldots,b_t(\lambda_t))^\top$.
However, since the biases in the observation
model~\eqref{eq:biased-observation-model} are unknown,
the corrected posterior mean cannot be computed directly.
We therefore use the uncorrected posterior mean $\mu_t$ and account for the bias-induced error via the available pointwise bounds. The following result provides confidence bounds based on $\mu_t$.

\begin{lemma}\label{lemma:bias-aware-confidence}
Let $\delta\in(0,1)$ and let $(\pi_t)_{t\geq 1}$ be a positive sequence satisfying $\sum_{t=1}^\infty \frac{1}{\pi_t}=1$.
Set $\beta_t=2\log\left(\frac{|\Lambda|\pi_t}{\delta}\right)$.
Then, with probability at least $1-\delta$, for all $\lambda\in \Lambda$ and all $t\geq 0$,
\begin{equation}\label{eq:confidence}
    |f(\lambda)-\mu_{t}(\lambda)|
    \leq \sqrt{\beta_{t+1}}\sigma_{t}(\lambda) + \rho_{t}(\lambda) \leq
    \Big(\sqrt{\beta_{t+1}}+\|
        \Sigma_{t}^{-1/2}\widehat b_{1:{t}}
    \|_2\Big)
    \sigma_{t}(\lambda).
\end{equation}
with $\rho_t(\lambda) \coloneqq \sum_{i=1}^{t} |\widehat b_{i} \,[k_{1:t}(\lambda)^\top \,  \left(K_t + \Sigma_t\right)^{-1}]_i|$, bias bounds $\widehat b_{1:t}
    \coloneqq
    \begin{pmatrix}
        \widehat b_1(\lambda_1) & \cdots & \widehat b_t(\lambda_t)
    \end{pmatrix}^\top$, and convention $\rho_0(\lambda)\coloneqq 0$ and $\|
        \Sigma_{0}^{-1/2}\widehat b_{1:{0}}
    \|_2 \coloneqq 0$.
\end{lemma}
From the confidence bounds, we may define the upper and lower confidence bounds for $t\geq0$,
\begin{align*}
&\UCB_t(\lambda) \coloneqq \mu_{t}(\lambda)+\sqrt{\beta_{t+1}}\sigma_{t}(\lambda) + \rho_{t}(\lambda),  &\LCB_t(\lambda) \coloneqq \mu_{t}(\lambda)-\sqrt{\beta_{t+1}}\sigma_{t}(\lambda) - \rho_{t}(\lambda) \,.
\end{align*}

This motivates the bias-aware GP-LCB acquisition rule 
\begin{equation}\label{eq:bias-aware-lcb}
    \lambda_{t+1} \in \argmin_{\lambda\in \Lambda} \LCB_t(\lambda), \quad t\geq 0.
\end{equation}
    Note that the larger upper confidence bound in Lemma \ref{lemma:bias-aware-confidence} is a rough estimate, which will be useful for the theoretical analysis, however is not relevant for the suggested practical algorithm, which uses the tighter bound for the acquisition rule. The crude bound allows us to  observe an additional exploration factor introduced to GP-LCB, due to the bias. In the following we denote this additional exploration factor by $\alpha_t \coloneqq \sqrt{\beta_{t+1}} + \|
        \Sigma_t^{-1/2}\widehat b_{1:t}
    \|_2$, $t\ge0$.

The additional term $\rho_t(\lambda)$ distinguishes our rule from standard GP-LCB by accounting for unknown bias in previous observations. Its magnitude depends on the bias bounds and the influence of these observations on the posterior mean at $\lambda$.
For inverse problems, lower accuracy in the lower-level solves typically reduce computational cost but widen the bias-aware confidence bounds, encouraging further exploration. Algorithm~\ref{alg:bias-aware-gp-lcb} summarizes the procedure.
\subsection{Main Results}
We first establish a high-probability bound on the cumulative regret of the bias-aware GP-LCB algorithm. The proof builds on the analysis of Srinivas et al.~\cite{Srinivas_2012} for the unbiased case and is related to the corruption-tolerant analysis of Bogunovic et al.~\cite{bogunovic2020corruption}.

\begin{theorem}\label{theorem:regret-bound}
    For $\delta \in (0,1)$ and $\beta_t = 2\log\left(\frac{|\Lambda|t^{2}\,\pi^{2}}{6\delta}\right)$, selecting points according to (\ref{eq:bias-aware-lcb}) results in the high-probability regret bound \[
        \Prob\left(R_T \leq 2 \alpha_{T-1} \sqrt{T C \gamma_T}\right) \geq 1- \delta,
    \]
    with $C \coloneqq 2\frac{\kappa^2}{\log(1+\kappa^2\sigma_{max}^{-2})}$, where $\sigma_{max} = \max_{\lambda \in \Lambda} \sigma_{\eps}(\lambda)$.
\end{theorem}

We may use Theorem \ref{theorem:regret-bound} to derive conditions on the bias control, which ensures sublinear regret. 
In the homoscedastic setting, where the observation noise has constant variance, the growth of the maximum information gain $\gamma_T$ has been studied in Srinivas et al.~\cite{srinivas10gaussian}, who establish sublinear growth rates for commonly used kernels; for example, $
    \gamma_T = \mathcal{O}\bigl((\log T)^{d+1}\bigr)$
for the squared exponential kernel, as well as sublinear bounds for Mat\'ern kernels.

Makarova et al.~\cite{makarova2021risk} show that the standard information-gain growth rates extend to the heteroscedastic setting provided that the pointwise noise variances are uniformly bounded from above and away from zero. Hence, the sublinear growth rates established for standard kernels in the homoscedastic setting continue to hold under bounded heteroscedastic noise.

\begin{corollary}[Polynomial bias decay]\label{cor:polynomial-bias}
Suppose that $\gamma_T=O(\log T)$ and that $\min_{\lambda\in\Lambda}\sigma_\eps(\lambda)>0$. If
$\widehat b_t=O(t^{-p})$ for some $p>0$, then the bias-aware GP-LCB algorithm has sublinear cumulative regret, i.e., $R_T=o(T)$.
\end{corollary}

While cumulative regret measures the performance of the sequential evaluation strategy, offline hyperparameter learning primarily concerns the quality of the parameter recommended after a finite computational budget. We therefore complement the regret analysis with an a-posteriori certificate for the optimality gap of the current recommendation, adapting a principle used by Makarova et al.~\cite{makarova2022automatic} to our bias-aware confidence bounds. Instead of recommending the posterior mean minimizer, we suggest to recommend the point with smallest UCB value.

\begin{proposition}[A-posteriori optimality certificate]
\label{theorem:certificate}
For each $t\ge0$, define the recommended parameter by $\widehat\lambda_{t}\in \arg\min_{\lambda\in\Lambda} \operatorname{UCB}_t(\lambda)$
and let $\eta_t\coloneqq
    \UCB_t(\widehat\lambda_t)
    -
    \min_{\lambda\in\Lambda}
    \LCB_t(\lambda)$.
Suppose that, for some $t\geq0$, $\LCB_t(\lambda) \leq f(\lambda) \leq \UCB_t(\lambda)$ for all $\lambda\in\Lambda.$ Then
\[
    f(\widehat\lambda_t)-f(\lambda^*)
    \leq
    \eta_t,
\]
where $\lambda^*\in\arg\min_{\lambda\in\Lambda}f(\lambda)$.
\end{proposition}

This yields a stopping criterion. For $\tilde{\eps}>0$, define the stopping time $\tau_{\tilde{\eps}} \coloneqq \inf\{t \geq 0 : \eta_t \leq \tilde{\eps}\}$ with $\inf \varnothing = \infty$. The termination argument follows the  principle that
a simultaneous regret bound admitting a subsequence converging
to zero yields finite termination with an accuracy guarantee (see Wang et al.~\cite[Lemma~3.1]{wang2026regret}).
We establish this property for the bias-aware certificate
under a condition on the accumulated approximation errors.

\begin{theorem}\label{thm:stopping}
    Assume that $\lim_{T \rightarrow \infty} \alpha_T \sqrt{\frac{\gamma_T}{T}}=0$ almost surely. Then for every $\tilde{\eps}>0$ we have $\tau_{\tilde{\eps}} < \infty$ almost surely. Moreover, for $\delta \in (0,1)$, we have \[
\mathbb{P}\left(f(\hat{\lambda}_{\tau_{\tilde{\eps}}})-f(\lambda^*)\leq \tilde{\eps}\right) \geq 1- \delta
\]

\end{theorem}

\section{Proofs of the main results}
In this section we provide proofs to the main results. 
\subsection{Confidence Bounds}
We first derive the confidence bounds for the uncorrected posterior mean under the biased observation model \eqref{eq:biased-observation-model} stated in Lemma \ref{lemma:bias-aware-confidence}. Since $\Lambda$ is finite, write $\Lambda=\{\lambda^{(1)},\ldots,\lambda^{(|\Lambda|)}\}$ and let $K\in\R^{|\Lambda|\times |\Lambda|}$ be the full kernel matrix, $K_{ij}=k(\lambda^{(i)},\lambda^{(j)})$. Since $K$ is positive semidefinite we can decompose $K=\Phi\Phi^\top$ and define the feature representation $\phi(\lambda^{(i)})=\Phi_{i,:}^\top\in\R^{|\Lambda|}$, denoting the rows of $\Phi$. Then $k(\lambda,\lambda')=\phi(\lambda)^\top\phi(\lambda')$. For a trajectory $\lambda_1,\ldots,\lambda_t$, let $\Phi_t=(\phi(\lambda_1),\ldots,\phi(\lambda_t))^\top \in \R^{t\times |\Lambda|}$, so that $K_t=\Phi_t\Phi_t^\top$ and $k_{1:t}(\lambda)=\Phi_t\phi(\lambda)$. The following representation of the posterior variance will be useful.

\begin{lemma}\label{lemma:posterior-variance}
Let $t\geq 1$. Then, for all $\lambda\in \Lambda$,
\[
    \sigma_t^2(\lambda)
    =
    \phi(\lambda)^\top
    (
        I+\Phi_t^\top\Sigma_t^{-1}\Phi_t
    )^{-1}
    \phi(\lambda).
\]
\end{lemma}

\begin{proof}
Using the posterior covariance formula and the feature representation above, we obtain
\begin{align*}
    \sigma_t^2(\lambda)
    =
    k(\lambda,\lambda)
    -
    k_{1:t}(\lambda)^\top
    (K_t+\Sigma_t)^{-1}
    k_{1:t}(\lambda) 
    &=
    \phi(\lambda)^\top
    [
        I
        -
        \Phi_t^\top
        (\Phi_t\Phi_t^\top+\Sigma_t)^{-1}
        \Phi_t
    ]
    \phi(\lambda).
\end{align*}
By the Woodbury identity (see Lemma \ref{lemma:woodbury}),
\[
    I
    -
    \Phi_t^\top
    (\Phi_t\Phi_t^\top+\Sigma_t)^{ -1}
    \Phi_t
    =
    (
        I+\Phi_t^\top\Sigma_t^{-1}\Phi_t
    )^{-1}.
\]
Substituting this identity gives the claim.
\end{proof}

We can now bound the error caused by using the uncorrected posterior mean instead of the bias-corrected one. In the following, an absolute value around a vector is meant element-wise.

\begin{lemma}\label{lemma:posterior-mean-error}
Let $t\geq 1$. Then, for all $\lambda\in \Lambda$,
\[
    |
        \mu_t(\lambda)-\mu_t^{\mathrm{corr}}(\lambda)
    |
    \leq \rho_t(\lambda)=\sum_{i=1}^{t} |\widehat b_{i} \,[k_{1:t}(\lambda)^\top \,  \left(K_t + \Sigma_t\right)^{-1}]_i |
    \leq
    \left\|
        \Sigma_t^{-1/2}\widehat b_{1:t}
    \right\|_2
    \sigma_t(\lambda).
\]
\end{lemma}
\begin{proof}
The first inequality follows by definition, since
\begin{align*}
        |\mu_t(\lambda) - \mu_t^{\mathrm{corr}}(\lambda)| = |k_{1:t}(\lambda)^\top(K_t + \Sigma_t)^{-1}b_{1:t}| 
        &\leq |k_{1:t}(\lambda)^\top(K_t + \Sigma_t)^{-1}|\,\hat{b}_{1:t}
\end{align*}
The proof of the second inequality is inspired by the proof of Lemma 2 in Bogunovic et al. \cite{bogunovic2020corruption}, who only considered the homoscedastic noise case.
To avoid carrying on the entry-wise absolute value in the following, observe that for any $a \in \R^t$, we have \[
|a^T| \, \hat{b}_{1:t} = \sup\{a^\top z\mid z\in\R^t,\ |z_i|\le \hat b_i \ \forall i=1,\dots, t\}.
\]
    Let $z\in \R^t$ with $|z_i|\le \hat b_i$ for all $i=1,\dots, t$. Using the feature representation, we obtain 
    \begin{align}
        k_{1:t}^\top(K_t + \Sigma_t)^{-1} z \notag 
        &= \label{eq:woodbury} \phi(\lambda)^\top \Phi_t^\top (\Phi_t \Phi_t^\top + \Sigma_t)^{-1} \, z \notag \\
        &= \phi(\lambda)^\top \Phi_t^\top \left( \Sigma_t^{-1} - \Sigma_t^{-1} \Phi_t (I + \Phi_t^\top \Sigma_t^{-1} \Phi_t)^{-1} \Phi_t^\top \Sigma_t^{-1}\right) z\\
        &= \phi(\lambda)^\top \left( I - \Phi_t^\top \Sigma_t^{-1} \Phi_t (I + \Phi_t^\top \Sigma_t^{-1} \Phi_t)^{-1}\right)\Phi_t^\top \Sigma_t^{-1} z \notag 
    \end{align}
    where in (\ref{eq:woodbury}) we apply Lemma \ref{lemma:woodbury} with $A=\Sigma_T$, $U=V^\top=\Phi_t$ and $S=I$. 

    We can now apply Corollary \ref{corollary:matrix-inverse} with $B=\Phi_t^\top \Sigma_t^{-1} \Phi_t$ to obtain
    \[
     k_{1:t}^\top(K_t + \Sigma_t)^{-1} z = \phi(\lambda)^\top \left(I + \Phi_t^\top \Sigma_t^{-1} \Phi_t  \right)^{-1} \Phi_t^\top \Sigma_t^{-1}z
    \]
    Now, define $V_t \coloneqq I + \Phi_t^\top \Sigma_t^{-1} \Phi_t$. Then by Cauchy-Schwarz inequality and 
Lemma \ref{lemma:posterior-variance}, \begin{align*}
    k_{1:t}^\top(K_t + \Sigma_t)^{-1} z = \phi(\lambda)^\top V_t^{-1} \Phi_t^\top \Sigma_t^{-1}z 
        &\le \sqrt{\phi(\lambda)^\top V_t^{-1} \phi(\lambda)} \, \sqrt{z^\top \Sigma_t^{-1} \Phi_t V_t^{-1} \Phi_t^\top  \Sigma_t^{-1} z} \\
        &= \sigma_t(\lambda) \, \sqrt{z^\top \Sigma_t^{-1} \Phi_t V_t^{-1} \Phi_t^\top  \Sigma_t^{-1} z}
\end{align*}
To bound the term under the root, we use again Lemma \ref{lemma:woodbury} and that $(\Phi_t \Phi_t^\top + \Sigma_t)^{-1}$ is positive definite, to observe that 
\begin{align*}
     \Sigma_t^{-1} - \Sigma_t^{-1} \Phi_t V_t^{-1} \Phi_t^\top \Sigma_t^{-1} = (\Phi_t \Phi_t^\top + \Sigma_t)^{-1} \succ 0 \qquad 
     \Longleftrightarrow \quad  \Sigma_t^{-1} \succ \Sigma_t^{-1} \Phi_t V_t^{-1} \Phi_t^\top \Sigma_t^{-1},
\end{align*}
and thus \[
z^\top \Sigma_t^{-1} \Phi_t V_t^{-1} \Phi_t^\top  \Sigma_t^{-1} z \leq z^\top \Sigma_t^{-1} z = \|\Sigma_t^{-\frac12} z \|_2.
\]
Since $\|\Sigma_t^{-\frac12} z \|_2 \leq \|\Sigma_t^{-\frac12} \hat{b}_{1:t} \|_2$ whenever $|z_i|\le \hat b_i$ for all $i=1,\dots,t$, we finally conclude 
\begin{align*}
|k_{1:t}^\top(K_t + \Sigma_t)^{-1}| \hat{b}_{1:t} = \sup\{k_{1:t}^\top(K_t + \Sigma_t)^{-1} z\mid |z_i|\le \hat b_i \ \forall i=1,\dots, t\} 
&\leq \|\Sigma_t^{-\frac12} \hat{b}_{1:t} \|_2 \, \sigma_t(\lambda).
\end{align*}
\end{proof}

\begin{remark}\label{rem:homoscedastic-bias-bound}
In the homoscedastic case $\sigma_\eps^2(\lambda)=\sigma_\eps^2$ for all $\lambda\in \Lambda$, the bound in Lemma~\ref{lemma:posterior-mean-error} simplifies to
\[
    \left|
        \mu_t(\lambda)-\mu_t^{\mathrm{corr}}(\lambda)
    \right|
    \leq
    \frac{1}{\sigma_\eps}
    \left\|
        \widehat b_{1:t}
    \right\|_2
    \sigma_t(\lambda).
\]
 This recovers the bound from Bogunovic et al.~\cite{bogunovic2020corruption}, who further assume a total bias budget $C\geq0$, such that $\|b_{1:t}\|_2 \leq C$.
\end{remark}
To prove Lemma \ref{lemma:bias-aware-confidence} we combine this error bound with the standard GP confidence interval.

\begin{proof}[Proof of Lemma \ref{lemma:bias-aware-confidence}]
For $t=0$, we have $\mu_0^{\mathrm{corr}}=\mu_0=0$ and $\rho_0=0$, so the claim follows from the standard GP confidence bound.
Fix $t\geq 1$ and $\lambda \in \Lambda$. By the triangle inequality,
\begin{align*}
    |f(\lambda)-\mu_{t}(\lambda)|
    &\leq
    |f(\lambda)-\mu_{t}^{\mathrm{corr}}(\lambda)|
    +
    |\mu_{t}^{\mathrm{corr}}(\lambda)-\mu_{t}(\lambda)|.
\end{align*}
The first term is controlled by the standard finite-domain GP confidence bound applied to the bias-corrected observations:
\[
    |f(\lambda)-\mu_{t}^{\mathrm{corr}}(\lambda)|
    \leq
    \sqrt{\beta_{t+1}}\,\sigma_{t}(\lambda)
\]
simultaneously for all $\lambda\in \Lambda$ and $t\geq 1$ with probability at least $1-\delta$. The second term is bounded by Lemma~\ref{lemma:posterior-mean-error}, applied at time $t$:
\[
    |\mu_{t}^{\mathrm{corr}}(\lambda)-\mu_{t}(\lambda)|
    \leq
    |k_{1:t}^\top(\lambda) \,  \left(K_t + \Sigma_t\right)^{-1} | \, \widehat b_{1:t} 
    \leq
    \left\|
        \Sigma_{t}^{-1/2}
        \widehat b_{1:t}
    \right\|_2
    \sigma_{t}(\lambda).
\]
Combining both inequalities gives the result.
\end{proof}
\subsection{Regret Bounds}
The following lemma is analogous to the approach discussed in the proof of Lemma 4 in Appendix B of Bogunovic et al. \cite{bogunovic2020corruption}.
\begin{lemma}\label{lemma:regret-bound}
    Fix some $t\geq 1$. Under the condition that 
    \eqref{eq:confidence} holds,
    the instantaneous regret is bounded by \[
    r_t \leq 2 \left( \sqrt{\beta_t} + \|\Sigma_{t-1}^{-1/2}\hat{b}_{1:t-1}\|_2 \right) \sigma_{t-1}(\lambda_t) = 2\alpha_{t-1}\sigma_{t-1}(\lambda_t).
    \]
\end{lemma}
\begin{proof}
Recall that $\lambda_t$ is chosen by the rule $\lambda_t \in  \arg\min_{\lambda\in\Lambda}\ \LCB_{t-1}(\lambda)$, we have
\[
    \LCB_{t-1}(\lambda_t) \leq \LCB_{t-1}(\lambda^\star).
\]
On the confidence event from Lemma~\ref{lemma:bias-aware-confidence} it holds,
\[
    \LCB_{t-1}(\lambda) \leq f(\lambda) \leq \UCB_{t-1}(\lambda) \qquad \text{for all } \lambda\in\Lambda.
\]
Hence, we have
\begin{align*}
    r_t = f(\lambda_t)-f(\lambda^\star)\leq \UCB_{t-1}(\lambda_t)-\LCB_{t-1}(\lambda^\star) &\leq \UCB_{t-1}(\lambda_t)-\LCB_{t-1}(\lambda_t) \\
    &= 2\sqrt{\beta_t}\,\sigma_{t-1}(\lambda_t) + 2\rho_{t-1}(\lambda_t). 
\end{align*}
By Lemma~\ref{lemma:posterior-mean-error} we conclude with
\[
    r_t\leq 2(\sqrt{\beta_t}+\|\Sigma_{t-1}^{-1/2}\widehat b_{1:t-1}\|_2) \sigma_{t-1}(\lambda_t).
\]
\end{proof}

In the next step, the aim is to control the posterior predictive variance along the sequence of queried points. 
Since, in our setting the observations in \eqref{eq:biased-observation-model} are biased with unknown bias distribution, the information-gain argument considered below is not applied to the biased observations, rather to the auxiliary unbiased observation model.
While the bias in \eqref{eq:biased-observation-model} influences the posterior mean and the selected points $\lambda_1,\dots,\lambda_T$, it does not affect the posterior covariance update. This update only depends on the kernel evaluated at the queried points, and the corresponding observation noise variances independent of the observed function values and their bias. Therefore, it is sufficient to consider the auxiliary unbiased observation model
\begin{equation}\label{eq:unbiased-aux}
    \widetilde z_t:= f(\lambda_t)+\varepsilon_t(\lambda_t),\quad t=1,\dots,T
\end{equation}
at the same queried points $\lambda_1,\dots,\lambda_T$. The information gain associated with this auxiliary observation model controls the posterior predictive variance in our biased observation model \eqref{eq:biased-observation-model}. Since
$\gamma_T$ in \eqref{eq:max-information-gain} is the maximum over all sequences in $\Lambda^T$, the bound applies in particular to every sequence of points generated by the bias-aware acquisition rule.

The following Lemma is analogous to \cite[Lemma~5.3]{Srinivas_2012} adapted to the heteroscedastic case.
\begin{lemma}
\label{lemma:information-gain-formula}
Fix any sequence  $\lambda_1,\ldots,\lambda_T\in\Lambda$ and consider the auxiliary unbiased observations $\widetilde z_t = f(\lambda_t)+\varepsilon_t(\lambda_t)$, $t\in\{1,\dots,T\}$, with independent
$\varepsilon_t(\lambda_t)\sim \mathcal{N}(0,\sigma_\varepsilon^2(\lambda_t))$. Then
\[I(\widetilde z_{1:T};f_{1:T}) = \frac{1}{2} \sum_{t=1}^T \log(1+\sigma_\varepsilon^{-2}(\lambda_t)\sigma_{t-1}^2(\lambda_t))\,.\]
\end{lemma}
\begin{proof}
The proof follows the argument of \cite[Lemma~5.3]{Srinivas_2012}, where we replace the constant noise covariance $\sigma_\varepsilon^2 I$ by  $\Sigma_T=\operatorname{diag}(\sigma_\varepsilon^2(\lambda_1),\ldots,\sigma_\varepsilon^2(\lambda_T))$. For the auxiliary Gaussian observation model, the mutual information between $\widetilde z_{1:T}$ and $f_{1:T}$ was computed as
\[
    I(\widetilde z_{1:T};f_{1:T}) = \frac12 \log \frac{\det(K_T+\Sigma_T)}{\det(\Sigma_T)}.
\]
Using the Schur complement and the definition of the posterior predictive variance, one can compute
\[
    \det(K_t+\Sigma_t) = \det(K_{t-1}+\Sigma_{t-1})(\sigma_\varepsilon^2(\lambda_t)+\sigma_{t-1}^2(\lambda_t)),
\]
and $\det(\Sigma_t) = \det(\Sigma_{t-1}) \sigma_\varepsilon^2(\lambda_t)$.
The claim then follows by
\[
    \frac{\det(K_T+\Sigma_T)}{\det(\Sigma_T)} =\prod_{t=1}^T(1+\sigma_\varepsilon^{-2}(\lambda_t)\sigma_{t-1}^2(\lambda_t))\,.
\]
\end{proof}

\begin{lemma}\label{lemma:posterior-variance-bound}
The sum of predictive standard deviations over the selected points can be bounded by \[
\sum_t^T \sigma_{t-1}(\lambda_t) \leq \sqrt{T C \gamma_T}
\]
with $C \coloneqq 2\frac{\kappa^2}{\log(1+\kappa^2\sigma_{max}^{-2})}$, where $\sigma_{max} = \max_{\lambda \in \Lambda} \sigma_{\eps}(\lambda)$.
\end{lemma}

\begin{proof}
    Firstly, following the proof of Lemma 5.4 in Srinivas et al. \cite{Srinivas_2012}, for some $t\geq 1$ we have \begin{align*}
    \sigma_{t-1}^2(\lambda_t) = \sigma_{\eps}^2(\lambda_t) \sigma_{\eps}^{-2}(\lambda_t)\sigma_{t-1}^2(\lambda_t) 
    & \leq \sigma_{\eps}^2(\lambda_t) \frac{\sigma_{\eps}^{-2}(\lambda_t) \sigma_{t-1}^2(\lambda_t)}{\log(1+\sigma_{\eps}^{-2}(\lambda_t) \sigma_{t-1}^2(\lambda_t))} \log\left(1+\sigma_{\eps}^{-2}(\lambda_t)\sigma_{t-1}^2(\lambda_t)\right) \\
    &\leq \sigma_{\eps}^2(\lambda_t) \frac{\sigma_{\eps}^{-2}(\lambda_t) \kappa^2}{\log(1+\sigma_{max}^{-2}\kappa^2)} \log\left(1+\sigma_{\eps}^{-2}(\lambda_t)\sigma_{t-1}^2(\lambda_t)\right) \\
    &= C \frac{1}{2} \log\left(1+\sigma_{\eps}^{-2}(\lambda_t)\sigma_{t-1}^2(\lambda_t)\right) 
    \end{align*}

   due to the monotonicity of $s\mapsto s/\log(1+s)$, together with $\sigma_{t-1}^2(\lambda_t)
    \leq k(\lambda_t,\lambda_t)
    \leq \kappa^2$ for all $t\geq 1$.
 
    By the Cauchy--Schwarz inequality,
\begin{align*}
    \Big(\sum_{t=1}^T\sigma_{t-1}(\lambda_t)\Big)^2 \leq T \sum_{t=1}^T \sigma_{t-1}^2(\lambda_t) &\leq \frac{TC}{2} \sum_{t=1}^T \log(1+\sigma_\varepsilon^{-2}(\lambda_t)\sigma_{t-1}^2(\lambda_t)) \\
    &=
    TC\,
    I(\widetilde z_{1:T};f_{1:T}) \leq
    TC\gamma_T,
\end{align*}
    where in the equality we apply Lemma \ref{lemma:information-gain-formula} for the auxiliary unbiased observation model \eqref{eq:unbiased-aux}.
\end{proof}

\begin{proof}[Proof of Theorem \ref{theorem:regret-bound}]
    By Lemma \ref{lemma:regret-bound} and \ref{lemma:posterior-variance-bound} with probability $1-\delta$ it holds
   
    \begin{equation*}
    R_T=\sum_{t=1}^T r_t \leq 2 \sum_{t=1}^T \alpha_{t-1} \sigma_{t-1}(\lambda_t) \leq 2 \alpha_{T-1}  \sum_{t=1}^T \sigma_{t-1}(\lambda_t) \leq 2 \alpha_{T-1} \sqrt{T \gamma_T C}\,,
    \end{equation*}
    where we used the monotonicity of $\beta_t$ and $\|\Sigma_{t-1}^{-1/2}\hat{b}_{1:t-1}\|_2$, and hence $\alpha_t$, in $t$.
\end{proof}

\begin{proof}[Proof of Corollary \ref{cor:polynomial-bias}]
Since $\gamma_T=\mathcal O(\log(T))$ and
$\beta_T=\mathcal O(\log (T))$, a sufficient condition
for sublinear regret is
$\|\Sigma_{T-1}^{-1/2}\widehat b_{1:T-1}\|_2
=o(\sqrt{T/\log (T)})$.
If $\hat{b}_t=O\!\left(\frac{1}{t^p}\right)$,
\[
\|\Sigma_{T-1}^{-1/2}\hat{b}_{1:T-1}\|_2
\leq C\|\hat{b}_{1:T-1}\|_2
= O\!\Big(\big(\sum_{t=1}^{T}\frac{1}{t^{2p}}\big)^{1/2}\Big)=\begin{cases}
O(1),
& p>\frac{1}{2}, \\[4pt]
O\!\left(\sqrt{\log(T)}\right),
& p=\frac{1}{2}, \\[4pt]
O\!\left(T^{\frac{1}{2}-p}\right),
& 0<p<\frac{1}{2}.
\end{cases}
\]

\end{proof}
\subsection{Optimality certificate}

\begin{proof}[Proof of Proposition \ref{theorem:certificate}]
    Let $t\ge0$ such that $\LCB_t(\lambda) \leq f(\lambda) \leq \UCB_t(\lambda)$. Under this confidence event, we observe $f(\hat{\lambda}_t) \leq \UCB_t(\hat{\lambda}_t).$
    Further by $
    f(\lambda^*) \geq \LCB_t(\lambda^*) \geq \min_{\lambda\in \Lambda} \LCB_t(\lambda),$
    together we obtain \[
    f(\hat{\lambda}_t) - f(\lambda^*)\leq \UCB_t(\hat{\lambda}_t) - \min_{\lambda\in \Lambda} \LCB_t(\lambda) = \eta_t
    \]
\end{proof}

To prove Theorem \ref{thm:stopping}, we first show some auxiliary results.
\begin{proposition}\label{prop:certificate-bound}
    For all $t\geq 0$, $\eta_t \leq 2 \alpha_t \sigma_t(\lambda_{t+1})$ a.s.
\end{proposition}
\begin{proof}
    By definition \begin{align*}
        \eta_t &= \UCB_t(\hat{\lambda}_t)- \LCB_t(\lambda_{t+1}) = \min_{\lambda \in \Lambda} \UCB_t(\lambda) - \LCB_t(\lambda_{t+1}) \\
        &\leq \UCB_t(\lambda_{t+1}) -\LCB_t(\lambda_{t+1}) =2 \left( \sqrt{\beta_{t+1}}\sigma_{t}(\lambda_{t+1}) + \rho_t(\lambda_{t+1}) \right) \le 2\alpha_t\sigma_{t}(\lambda_{t+1}
        )\,.
    \end{align*}
\end{proof}
\begin{theorem}\label{thm:certificate-bound}
    Let $(\alpha_t)_{t\geq 0}$ be non-decreasing. Then for all $T\geq 1$ we have: \[
     \min_{0\leq t \leq T-1}\eta_t  \leq 2 \alpha_{T-1} \sqrt{\frac{C_\sigma \gamma_T}{T}}. 
    \]
\end{theorem}
\begin{proof}
From Proposition \ref{prop:certificate-bound}, $\eta_t \leq 2 \alpha_t \sigma_t(\lambda_{t+1})$. Thus,
\begin{align*}
    \min_{0\leq t \leq T-1} \eta_t \leq \frac{1}{T} \sum_{t=0}^{T-1} \eta_t \leq \frac{2}{T}\sum_{t=0}^{T-1} \alpha_t \sigma_t(\lambda_{t+1}) &\leq \frac{2 \alpha_{T-1}}{T}\sum_{t=0}^{T-1}  \sigma_t(\lambda_{t+1}) \\
    &\leq \frac{2 \alpha_{T-1}}{T} \sqrt{T C_\sigma \gamma_T} = 2 \alpha_{T-1} \sqrt{\frac{C_\sigma \gamma_T}{T}}
\end{align*}
\end{proof}

\begin{proof}[Proof of Theorem \ref{thm:stopping}]
Fix $\tilde{\eps}>0$. Due to $\alpha_{T-1}\leq\alpha_T$, $\lim_{T\to\infty}\alpha_T\sqrt{\gamma_T/T}=0$ almost surely and Theorem~\ref{thm:certificate-bound} we have \[\lim_{T\rightarrow \infty} \min_{0\leq t \leq T-1}\eta_t = 0\quad \text{almost surely}\,.\]

Hence, almost surely, there exists some finite $T$ and $t\in\{0,\ldots,T-1\}$ such that $\eta_t\leq\widetilde\varepsilon$. Therefore, $\tau_{\widetilde\varepsilon}<\infty$ almost surely.

For the second assertion, let $\mathcal E_\delta$ denote the simultaneous confidence event from Lemma~\ref{lemma:bias-aware-confidence}, for which $\mathbb P(\mathcal E_\delta)\geq1-\delta$. On $\mathcal E_\delta$, Proposition~\ref{theorem:certificate} holds for every $t\geq0$. Since $\tau_{\widetilde\varepsilon}<\infty$ almost surely, we obtain on $\mathcal E_\delta$ that $f(\widehat\lambda_{\tau_{\widetilde\varepsilon}})-f(\lambda^\star) \leq \eta_{\tau_{\widetilde\varepsilon}} \leq \widetilde\varepsilon$ implying the assertion.

\end{proof}

\section{Numerical experiments}

We evaluate our bias-aware Bayesian optimization method on two linear inverse problems. The code and the raw results of all experiments are available at
\url{https://github.com/MBPrdctns/BOVIP}. In both experiments we consider the regularized inner objective
\[
g_{\lambda,\tau,\nu, y}(x)
\coloneqq
\frac{1}{2}\|Ax-y\|_2^2
+\frac{\lambda}{2}\|Lx\|_2^2
+\tau TV_\nu(x),
\qquad \lambda,\tau,\nu>0, \, y\in \YM
\]
and define the corresponding reconstruction by
\[
X_{(\lambda,\tau,\nu)}(y)
\coloneqq
\argmin_{x\in\XM} g_{\lambda,\tau,\nu, y}(x).
\]
The experiments examine the trade-off between inner-solve accuracy, optimization performance and computational cost, as well as the resulting bias bounds and optimality certificates.

\subsection{Signal denoising}

Our first experiment considers a one-dimensional signal denoising problem inspired by Erhardt \& Roberts~\cite{ehrhardt2021inexact} and Staudigl et al.~\cite{staudigl2025derivative}. Let
$C\sim U\left(\left[\frac18,\frac14\right]\right)$ and $R\sim U\left(\left[\frac38,\frac78\right]\right)$ and define a random piecewise-constant signal by
\[
X(s)
=
\begin{cases}
1, & C(\omega)\leq s\leq R(\omega),\\
0, & \text{otherwise}.
\end{cases}
\]
We discretize the unit interval using the grid points
$s_i=\frac{i}{n_x}$ for $i=1,\ldots,n_x=256$,

and generate noisy observations according to
\[
Y(s_i)=X(s_i)+\eta Z_i,
\qquad i=1,\ldots,n_x,
\]
where $Z_1,\ldots,Z_{n_x}$ are independent standard Gaussian random variables and $\eta =\frac{1}{\sqrt{1000}}$. Hence, $\XM=\YM=\R^{n_x}$, and the forward operator $A$ is the identity.

For the Tikhonov regularization term, we choose $L$ such that $L^2=\frac{1}{1000}\Delta$,
where $\Delta$ denotes the discretized Laplace operator. The smoothing parameter of the total variation regularizer is fixed at
$\nu=10^{-2.5}$.
We optimize over the remaining regularization parameters $(\lambda,\tau)$. The parameter space $\Lambda$ is a $20\times20$ Cartesian grid, where the candidate values for $\lambda$ and $\tau$ are logarithmically spaced over
$
\lambda\in[10^{-7},10^7]$ and $
\tau\in[10^{-7},1]$.

We place a zero-mean Gaussian process prior on the outer objective with a $2d$-squared-exponential kernel, unit length scales, and prior standard deviation $\sqrt{1000}$. We set the confidence parameter to $\delta=0.05$, yielding confidence bounds with confidence level $1-\delta=0.95$.

We run the bias-aware Bayesian optimization algorithm for $T=400$ outer iterations. At each iteration, the corresponding inner problems are solved using L-BFGS~\cite{liu1989limited} until the prescribed accuracy is reached, subject to a maximum of $25\,000$ L-BFGS iterations. The empirical outer loss is computed from $16$ samples, and the corresponding sample variance is used as an estimate of the observation noise variance. We enforce the desired inner accuracy using the a-posteriori stopping criterion. In particular, after terminating the inner solver, the resulting bound on the reconstruction error is
\[
\hat b
=
\frac{\sqrt{n_x}}{\mu_{\lambda,\tau,\nu,y}}
\left\|\nabla g_{\lambda,\tau,\nu, y}(x)\right\|_2,
\]
where $\mu_{\lambda,\tau,\nu,y}$ denotes the strong-convexity constant of the inner objective. This quantity provides the bias bound used by the bias-aware acquisition function.
To evaluate the optimization performance independently of the accuracy used during training, we construct a high-accuracy reference lookup table. For every parameter combination in $\Lambda$, we solve the corresponding inner problem using an accuracy tolerance of $10^{-15}$ and record the resulting outer empirical loss computed on a reference set of $64$ fixed samples that is independent of the samples used during Bayesian optimization. Consequently, every parameter selected by the BOVIP algorithm can be mapped to a common high-accuracy reference loss.

We compare five inner-accuracy schedules. As baselines, we use three fixed schedules with tolerances $10$, $10^{-4}$ and $10^{-8}$, representing low-, medium and high-accuracy inner solves, respectively. In addition, we consider two polynomially decaying schedules of the form
\[
\hat{b}_k=\frac{10}{k^p},
\qquad
p\in\{1,2\},
\qquad
k=1,\ldots,400,
\]
where $k$ denotes the outer iteration. 

\begin{figure}
    \centering
    \includegraphics[width=0.9\linewidth]{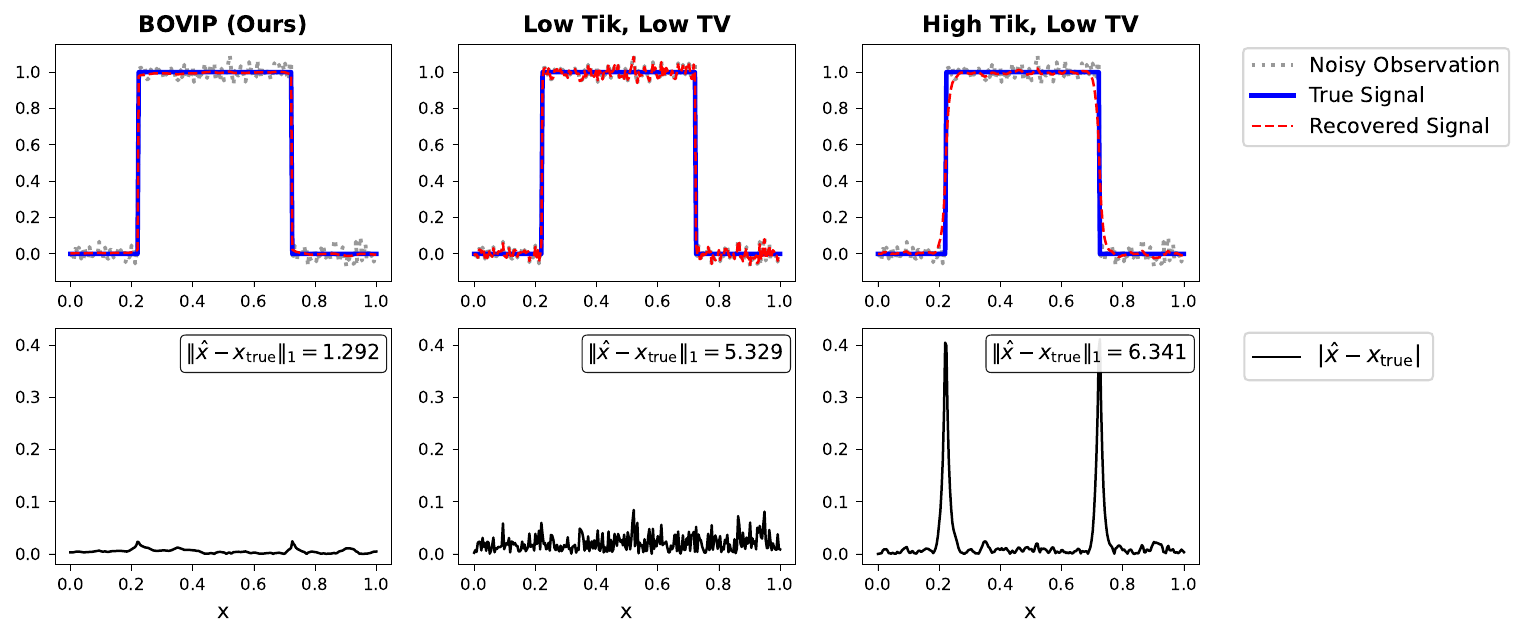}
    \caption{Reconstructions and absolute pointwise reconstruction errors for $3$ different regularization parameters: (i) \textbf{BOVIP:} Using the optimized parameters (ii) \textbf{Low Tik, Low TV:} $\lambda=10^{-3}, \tau=10^{-3}$  (iii) \textbf{High Tik, Low TV:} $\lambda=10^{-1}, \tau=10^{-3}$}
    \label{fig:signal-bip-reconstructions}
\end{figure}

First, Figure~\ref{fig:signal-bip-reconstructions} shows reconstructions and pointwise absolute error obtained by solving the variational objective for three different hyperparameter combinations. The first column uses the hyperparameters identified by BOVIP with the polynomially decaying accuracy schedule with $p=2$. For comparison, the remaining columns use manually selected hyperparameters.

\begin{figure}
    \centering
    \includegraphics[width=\linewidth]{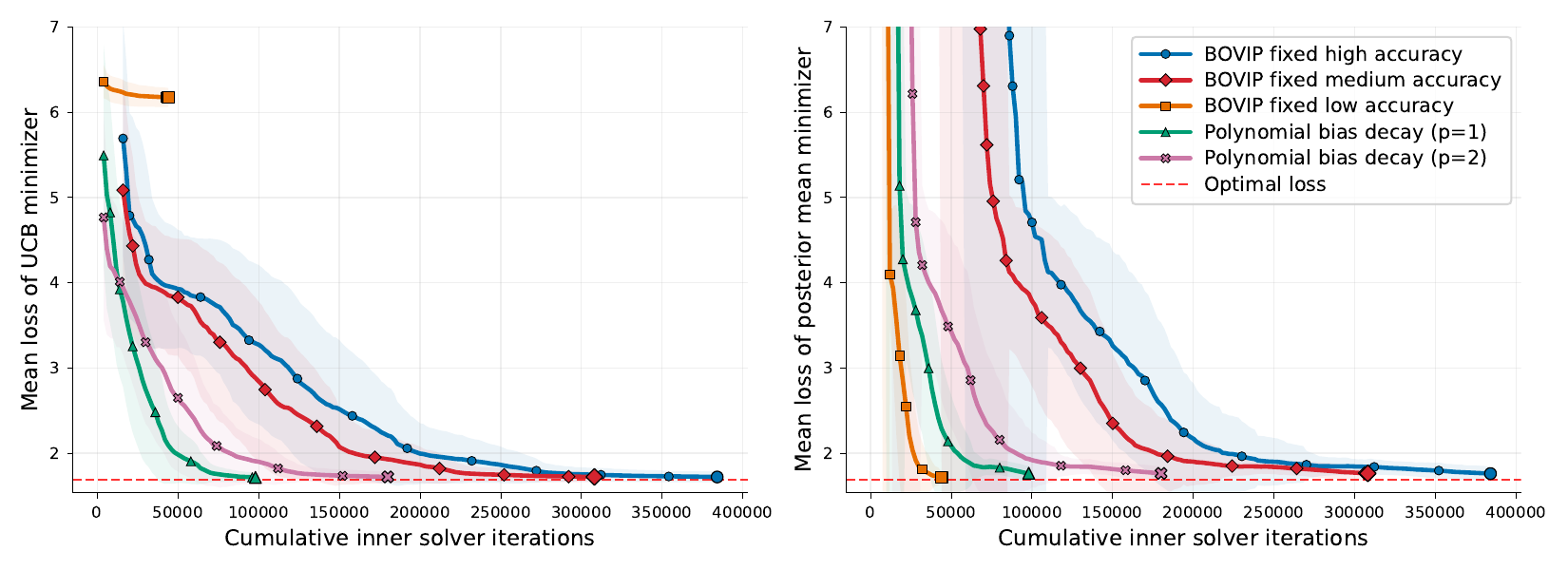}
    \caption{\textbf{Left:} Mean losses $\pm$ standard deviation over $1000$ seeds for the signal denoising problem using the certified recommendation rule and different accuracy schedules. \textbf{Right:} Mean losses $\pm$ standard deviation over $1000$ seeds for the signal denoising problem using the minimizer of the posterior mean and different accuracy schedules. }
    \label{fig:signal-denoising-results}
\end{figure}

Figure~\ref{fig:signal-denoising-results} compares the five accuracy schedules.
Parameter estimates generated during optimization are evaluated via the reference lookup table and plotted against the cumulative inner solver iterations.
The left plot reports the reference loss of the recommended parameter $\hat{\lambda}_k \in \argmin_{\lambda\in\Lambda} \operatorname{UCB}_k(\lambda),$
whereas the right plot shows that of the posterior mean minimizer. 

\begin{figure}[h]
    \centering
    \includegraphics[width=0.5\linewidth]{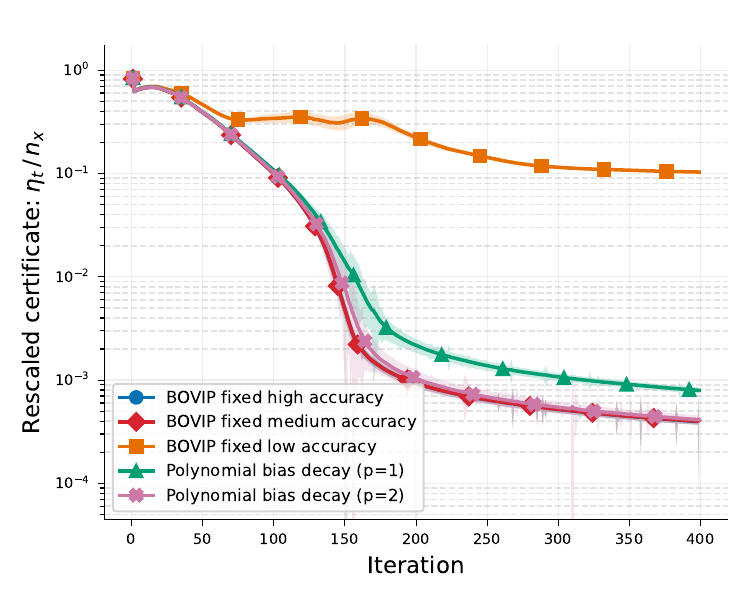}
    \caption{Dimension-scaled certificate during optimization of the regularization parameters for the signal denoising problem.}
    \label{fig:signal-denoising-certificate}
\end{figure}

For the recommended parameter, all
but the fixed low-accuracy schedule converge to the optimal reference loss. However, the polynomially decaying schedules require substantially fewer inner iterations while still identifying high-quality regularization
parameters.
For the posterior mean minimizer, even the fixed low-accuracy run converges. However, the recommended parameter is preferable in practice as it minimizes the optimality-gap certificate. Figure~\ref{fig:signal-denoising-certificate} shows the corresponding certificates from Proposition~\ref{theorem:certificate}, scaled by dimension $n_x$.

After $400$ outer iterations, the fixed high-accuracy, fixed medium-accuracy, and the polynomially decaying
schedule with $p=2$ certify the lowest optimality gap, while the certificate for the fixed low accuracy seems to plateau at a high value. 

\subsection{Computed tomography}

Our second experiment considers a 2D computed tomography problem based on the classical Shepp--Logan phantom \cite{shepp1974fourier}. Instead of a fixed phantom, we construct a stochastic variant that generates a distribution of related ground-truth images.

The modified Shepp--Logan phantom consists of ten ellipses with prescribed reference intensities, positions, axis lengths, and orientations. Samples are generated by randomly perturbing these parameters. 
The resulting distribution preserves the characteristic structure of the Shepp--Logan phantom while allowing for moderate variations in geometry and intensity.

Each realization is discretized on a $128\times128$ Cartesian grid, giving $X\in\mathbb{R}^{16384}$. For a realization $X$, the corresponding noisy tomographic measurements are generated according to
\[
    Y = AX + \xi,
    \qquad
    \xi \sim \mathcal{N}(0,0.01^2 I),
\]
where $A$ denotes the discrete Radon transform. We use $100$ projection angles and $100$ parallel rays per angle, resulting in $10{,}000$ measurements per realization. For the regularization terms, we set $L=I$ and fix the smoothing parameter of the total variation regularizer at $\nu=10^{-3}$. We optimize over the regularization parameters $(\lambda,\tau)$ on a $40\times40$ Cartesian grid, with $\lambda$ and $\tau$ logarithmically spaced over $\lambda \in [10^{-5},10^5]$ and $\tau \in [10^{-7},1].$

\begin{figure}
    \centering
    \includegraphics[width=0.9\linewidth]{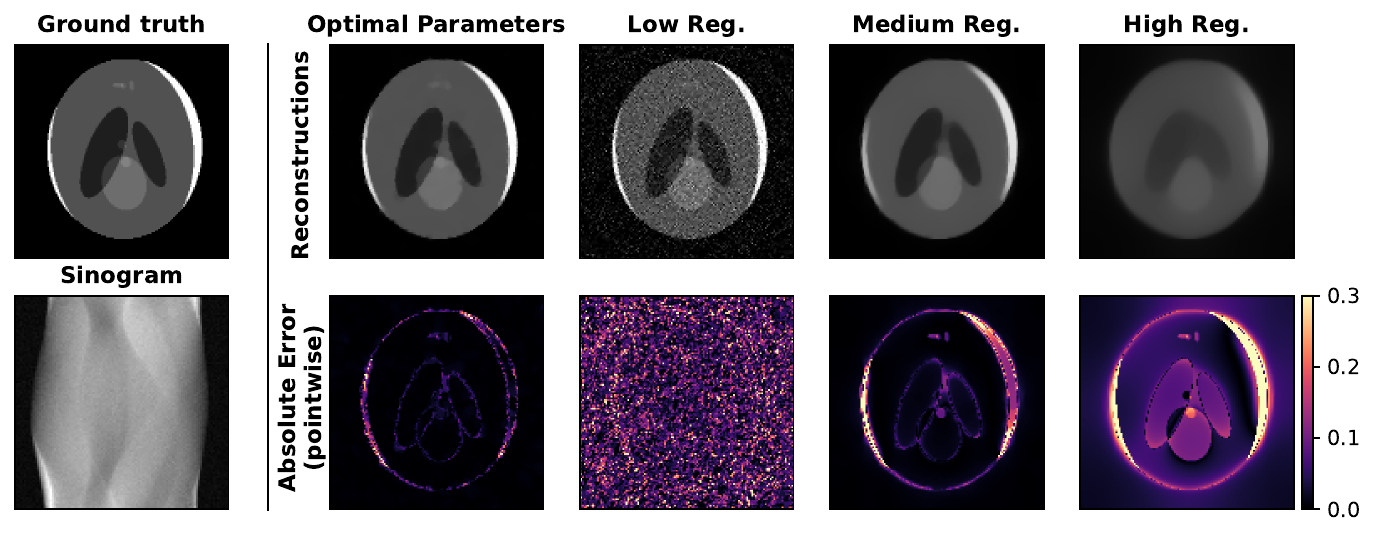}
    \caption{\textbf{Left:} Sample from the modified Shepp-Logan-Problem and noisy sinogram. \textbf{Right:} Reconstructions and pointwise absolute error for different regularization parameters: (i) \textbf{Optimal Parameters:} Using the optimized parameters (ii) \textbf{Low Regularization:} $\lambda=10^{-5}, \tau=10^{-5}$ (iii) \textbf{Medium Regularization:} $\lambda=10^{-2}, \tau=10^{-2}$ (iv) \textbf{High Regularization:} $\lambda=10^{-1}, \tau=10^{-1}$.}
    \label{fig:shepp-logan}
\end{figure}

The first column of Figure~\ref{fig:shepp-logan} shows one realization of the stochastic Shepp--Logan phantom together with its noisy Radon transform. The remaining columns show reconstructions and pointwise absolute reconstruction errors for different choices of $(\lambda,\tau)$, with the minimizer shown in the second column. In particular, the small high-intensity ellipses are recovered for the grid-optimal parameters, but lost for the displayed non-optimal parameter choices.

As in the signal-denoising experiment, we place a zero-mean Gaussian process prior on the outer objective and use a two-dimensional squared-exponential kernel. Based on warm-up evaluations at $10$ parameter pairs, we set the length scales to $2$ in both dimensions and the prior variance to $1500^2$. The remaining BOVIP parameters are chosen as in the first experiment. We compare fixed inner-solve accuracies
\[
    \widehat b_t \equiv 10^3,
    \qquad
    \widehat b_t \equiv 10,
    \qquad
    \widehat b_t \equiv 10^{-2},
\]
again corresponding to low, medium, and high accuracy, respectively, with two polynomially decaying accuracy schedules. While the polynomial schedules in signal-denoising were relatively insensitive to the decay rate $p$ and the initial accuracy, we observed a substantially stronger dependence on these parameters in computed tomography. We therefore also consider an adaptive schedule that couples the prescribed inner-solve accuracy directly to the magnitude of the exploration term in the acquisition function. More precisely, we set
\[
    \widehat b_t
    = 0.01 \, \sqrt{\beta_t} \sigma_{t-1}(\lambda_{t}).
\]
This choice is related to the uncertainty-based fidelity selection
in MF-GP-UCB~\cite{kandasamy2016gaussian}: both adjust
evaluation accuracy according to surrogate uncertainty.
Consequently, larger inner-solve errors are permitted while the exploration term is large, with increasing accuracy required as it decreases. Unlike the polynomial schedules, the resulting accuracy is therefore determined by the current uncertainty of the outer optimization instead of solely by the iteration number.

\begin{figure}
    \centering
    \includegraphics[width=\linewidth]{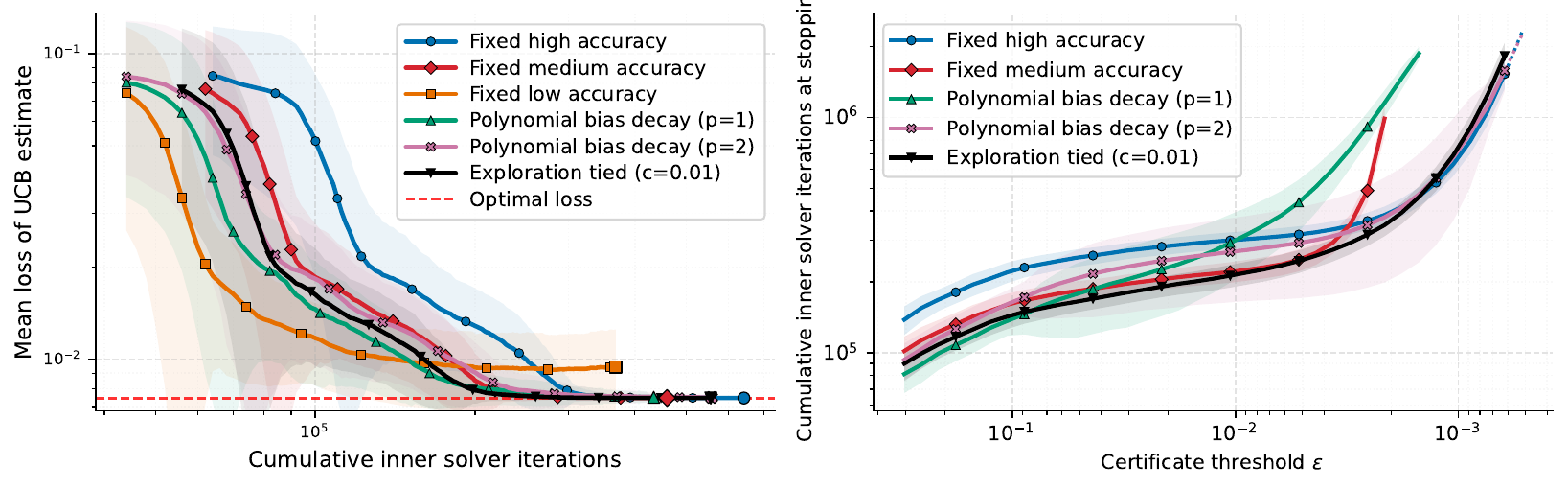}
    \caption{\textbf{Left}: Dimension-scaled loss of the certified recommended parameters for different accuracy schedules. \textbf{Right:} Solver cost to reach a certain dimension-scaled certificate threshold for different accuracy schedules.}
    \label{fig:shepp-logan-loss-certificate}
\end{figure}

Figure~\ref{fig:shepp-logan-loss-certificate} compares the recommendation loss and the corresponding a-posteriori optimality certificate acorss accuracy schedules. Again, losses in the left panel are evaluated using a precomputed high-accuracy lookup table. All but the fixed low-accuracy schedule converge to low-loss parameters, while the decaying schedules reduce the computational effort compared with the fixed high-accuracy run. Although the fixed medium-accuracy strategy achieves a similar recommendation loss to the polynomial schedule with $p=2$, the latter yields a smaller certified optimality gap, as shown in the right panel. Moreover, the adaptive schedule tied to the exploration term exhibits lower variability across seeds and performs well without tuning the decay rate and initial accuracy required by the polynomial schedules.

For both inverse problems, we additionally investigated the performance of the standard GP-LCB acquisition rule under the same accuracy schedules, neglecting the bias correction in the confidence bounds. We did not observe substantial differences in the empirical optimization performance. However, in contrast to the bias-aware confidence bounds, the standard confidence bounds do not generally provide the probabilistic guarantees required for the a-posteriori optimality certificate under biased observations. Moreover, as illustrated in Example \ref{ex:gp-lcb}, neglecting the observation bias can also adversely affect the optimization performance.

\section{Conclusion}
We developed a bias-aware Bayesian optimization approach for bilevel learning in inverse problems. Computable error bounds for inexact lower-level solutions are propagated into the confidence bounds and acquisition rule, allowing evaluation accuracy to be balanced against computational cost. Under the stated probabilistic assumptions, we established high-probability regret bounds and adapted confidence-gap certification to obtain a stopping criterion with finite-termination and accuracy guarantees. Numerical experiments on signal denoising and computed tomography demonstrated that varying the lower-level accuracy can reduce computational effort while maintaining accurate hyperparameter selection. The theoretical analysis thus provides a principled motivation for incorporating numerical approximation errors into Bayesian optimization, while the numerical experiments investigate the practical benefits of this design beyond the idealized probabilistic assumptions underlying the guarantees. Future work will investigate adaptive accuracy schedules that respond to the uncertainty of the Bayesian optimization surrogate, motivated by the results of the exploration-based schedule in the computed tomography experiment.

\appendix

\section{Auxiliary results}

\begin{proof}[Proof of Proposition~\ref{prop:biased-gp-ucb-failure}]
We work on the event $\mathcal{E}_T
    \coloneqq
    \{
        |\eps_t|\leq \zeta_T
        \text{ for all } t=1,\ldots,T
    \}$.
For $\eps\sim\mathcal{N}(0,\sigma_\eps^2)$, the Gaussian tail bound gives $\mathbb{P}(|\eps|>\zeta_T)
    \leq
    2\exp(
        -\zeta_T^2/2\sigma_\eps^2
    )
    =
    \frac{\delta}{T}$.
Therefore, by a union bound, $\mathbb{P}(\mathcal{E}_T)\geq 1-\delta$. We now condition on $\mathcal{E}_T$. Since the two points are independent under the prior, observations at one point do not affect the posterior distribution at the other point. After $m$ observations at a point $\lambda$, the posterior mean and standard deviation are
\[
    \mu^{(m)}(\lambda)
    =
    \frac{1}{\sigma_\eps^2+m}
    \sum_{j=1}^m y^{(j)}(\lambda),
    \qquad
    s^{(m)}(\lambda)
    =
    \frac{\sigma_\eps}{\sqrt{\sigma_\eps^2+m}}.
\]

If $\lambda^\star$ is observed only once, then on $\mathcal{E}_T$, for all $t=2,\dots, T$, 
\[
    \LCB_{t-1}(\lambda^\star)
    \geq
    \frac{B-\Delta-\zeta_T}{\sigma_\eps^2+1}
    -
    \sqrt{\beta_T}
    \frac{\sigma_\eps}{\sqrt{\sigma_\eps^2+1}}.
\]
By the assumed lower bound on $B$, the right-hand side is strictly larger than $\zeta_T$.

On the other hand, if $\lambda^-$ is selected in all rounds after initialization, then for $t\geq 3$ we have the upper bound
\[
    \mu_{t-1}(\lambda^-)
    \leq
    \frac{-B+(t-2)\zeta_T}{\sigma_\eps^2+t-2}.
\]
Since
\[
    \frac{-B+(t-2)\zeta_T}{\sigma_\eps^2+t-2} < \zeta_T-\frac{B+\sigma_\eps^2\, \zeta_T}{\sigma_\eps^2+t-2}
    <
    \zeta_T,
\]it follows that
\[
    \LCB_{t-1}(\lambda^-)
    \leq
    \mu_{t-1}(\lambda^-)
    <
    \zeta_T
    <
    \LCB_{t-1}(\lambda^\star).
\]
Thus \GPUCB selects $\lambda^-$ at round $t$. By induction, this holds for all $t=3,\ldots,T$ on $\mathcal{E}_T$. Since $\mathbb{P}(\mathcal{E}_T)\geq 1-\delta$, the claim follows.
\end{proof}

\begin{lemma}[Woodbury \cite{woodbury1950inverting}]\label{lemma:woodbury}
    Let $A\in \R^{n \times n}$ and $S\in \R^{m \times m}$ be invertible and $U\in \R^{n \times m}, V \in \R^{m \times n}$. Then \[
(A+UCV)^{-1} = A^{-1} -  A^{-1} U (C^{-1} +VA^{-1} U)^{-1} V A^{-1}.
\]
\end{lemma}
\begin{corollary}\label{corollary:matrix-inverse}
    Let $B \in \R^{n\times n}$ be a positive semi-definite matrix, then \[
    (I_{n \times n} + B)^{-1} = I_{n \times n} - B(I_{n \times n}+B)^{-1}.
    \]
\end{corollary}

\section*{Acknowledgments}
The authors acknowledge support by the state of Baden-Württemberg through bwHPC. During the preparation of this manuscript, AI tools were used to assist with improving the formulation, clarity, and grammar of the text, as well as with identifying and exploring relevant literature. AI tools were also used to discuss mathematical ideas and suggest improvements to mathematical proofs. Additionally, they assisted with the implementation of selected functions within predefined class structures and for plotting code. The authors assume responsibility for all content.

\bibliographystyle{plain}
\bibliography{Bibliography}

\appendix

\end{document}